\documentclass[preprint,11pt,nopreprintline]{elsarticle}
\usepackage[a4paper,textwidth=153mm,textheight=239mm,centering]{geometry}
\usepackage{amsmath,amssymb}
\usepackage{amsthm}
\let\ElsevierAppendix\appendix
\renewcommand{\appendix}{\ElsevierAppendix\renewcommand{\thesection}{\Alph{section}}}
\usepackage[unicode,hidelinks]{hyperref}
\hypersetup{pdftitle={Stochastic order, Scott products and retracts of dcpos},pdfauthor={Wei Ji and Xiaoquan Xu},pdfsubject={Domain theory and continuous valuations}}
\newcommand{\Ccal}{\mathcal C}
\newcommand{\Rcal}{\mathcal R}
\newcommand{\N}{\mathbb N}
\numberwithin{equation}{section}
\newtheorem{theorem}{Theorem}[section]
\newtheorem{lemma}[theorem]{Lemma}
\newtheorem{corollary}[theorem]{Corollary}
\newtheorem{proposition}[theorem]{Proposition}
\theoremstyle{remark}

\begin{document}
\begin{frontmatter}
\title{Stochastic order, Scott products and retracts of dcpos\tnoteref{funding}}
\tnotetext[funding]{This research was supported by the National Natural Science Foundation of China
(Grant Nos.~12471070 and~12071199).}
\author[guilin]{Wei Ji}
\author[nanchang]{Xiaoquan Xu\corref{corresponding}}
\ead{xiqxu2002@163.com}
\cortext[corresponding]{Corresponding author.}
\address[guilin]{School of Mathematics and Statistics, Guilin University of Technology,
Guilin 541004, China}
\address[nanchang]{School of Computer Information Engineering, Nanchang Institute of Technology,
Nanchang 330044, China}
\nonumnote{December 6, 2026.}

\begin{abstract}
An order product of members of Xu's retract class of dcpos belongs to the
class precisely when all but finitely many factors are disjoint unions of
pointed dcpos. For families with at most countably many isomorphism types,
a coproduct exists precisely when the minimum numbers of nonpointed factors
in representations of the summands are uniformly bounded. At most one
additional nonpointed factor is then needed, and this bound is sharp.
For dcpos of singletons and initial segments of countable scattered orders,
we characterize arbitrary coproducts by their orders of ascending cuts.
When principal ideals are chains, the subprobability valuation space belongs
to the class exactly when the base has finitely many maximal elements.
Stochastic order on probability laws preserves and reflects exactness on
countable pointed dcpos. This yields compatible finite Scott products for
the subprobability valuation spaces of positive finite powers of Johnstone's
dcpo. At the second iteration a fixed sequence of evaluation marginals
determines the greatest interval mixture below each valuation. Barycenter
fibres over multiples of the greatest valuation split into order intervals,
in each of which only the upper endpoint admits a finite measure extension
on the Scott Borel sets.
\end{abstract}

\end{frontmatter}

\section{Introduction}
If the Scott topology on $P\times Q$ is the product topology, the
Fubini--Tonelli identity holds for continuous valuations on $P$ and $Q$
\cite[Proposition~4.1 in the preprint]{GLJT}. This gives one approach to the
Jones--Plotkin problem \cite{JonesPlotkin}. Lawson and Xu studied this
product-topology identity using countably many locally compact subspaces
\cite{LawsonXu}. Xu obtained compatible finite Scott products for a class
$\Ccal$ of products of countably tested factors, all but finitely many
pointed, and for its class $\Rcal$ of Scott-continuous retracts
\cite{XuFirst,XuSecond}.

Which constructions preserve $\Rcal$, and when does product compatibility
persist outside it? For Xu's Questions~8.1 and~8.2 \cite{XuSecond}, the
finite powers of a single algebraic dcpo $P$ have unbounded rank. Their
order product lies outside $\Rcal$ and their coproduct does not exist in
$\Rcal$ (Theorem~\ref{st:coproduct}). Their disjoint union is itself
algebraic and occurs as a Scott-open subset of a member of $\Rcal$. This
also answers Question~8.3 and the open part of Question~8.4.
The common lower bounds of two points of $P$ form a countably infinite
antichain. Its subprobability simplex is Scott closed in a member of
$\Rcal$ and appears as the common lower bounds of two Dirac masses in both
valuation spaces of $P$ (Theorem~\ref{val:both} and
Proposition~\ref{val:finite}). This gives the closed part of Question~8.4
and both parts of Question~8.5.

Theorems~\ref{st:boundedcoproduct}, \ref{st:powers} and~\ref{st:open}
give criteria for coproducts, order products and Scott-open subsets of
powerset lattices. For Scott-closed subsets of unit cubes the first failure
occurs in dimension three (Theorem~\ref{st:closed}). Chen characterized
bases with bounded-complete continuous subprobability valuation spaces by
the condition that each principal ideal is a chain \cite[Theorem~4.3]{ChenRB}.
Within this class of bases, Theorem~\ref{val:classification} characterizes
membership of the valuation space in $\Rcal$ by finiteness of the set of maximal elements.

To study products outside $\Rcal$, we use stochastic order. On a continuous dcpo the
subprobability powerdomain has a basis of finite rational simple valuations
\cite[Theorem~8.2]{JonesPlotkin}, and it reflects continuity
\cite[Theorem~4.5(1)]{LyuKou}. On countable pointed dcpos we show that
stochastic order on probability laws preserves and reflects exactness
(Theorem~\ref{law:exact}). Tests on finite rational laws then yield a
larger class with compatible finite Scott products
(Theorem~\ref{law:criterion} and Corollary~\ref{end:class}).

Johnstone's dcpo $J$ gives a concrete family in this larger class.
The subprobability valuation spaces of $J^d$, $d\geq1$, lie outside $\Rcal$.
We extend the one-dimensional decomposition of Goubault-Larrecq and Jia
\cite[Theorem~3.4]{GLJ} to represent them by stochastic orders
(Theorem~\ref{jp:powers}). At the second iteration we identify the greatest
interval mixture below any valuation. On the ray through the greatest
first-order valuation we describe every barycenter fibre and determine
which of its members admit measure extensions
(Theorem~\ref{second:retract} and Corollary~\ref{second:pure-fibres}).
At each finite valuation depth, Proposition~\ref{end:reduction} reduces
product compatibility to testing squares of objects generated from a
single countably tested dcpo.

\subsection*{Notation}
All dcpos and directed sets are nonempty, and we use the axiom of choice. We write $\sigma(P)$ for
the Scott topology, $\Sigma P$ for the resulting space and $\N=\{0,1,\ldots\}$. An upper set $U$ is
Scott open if every directed set with supremum in $U$ meets $U$. A \emph{complete test family} is a
family of directed sets for which this test suffices for all upper sets. Countable includes finite.
A pointed dcpo has a least element. The class $\Ccal$ consists, up to order isomorphism, of
products of dcpos with countable complete test families, all but finitely many pointed. We write
$P\in\Rcal$ when $P$ admits Scott-continuous maps $P\xrightarrow{e}B\xrightarrow{r}P$ with $B$ such
a product and $re=\mathrm{id}_P$. The term \emph{representing product} will always refer to this
representation.

A continuous valuation on $P$ is a strict, monotone, modular map from $\sigma(P)$ to $[0,\infty]$
preserving directed unions. We write $\mathcal V(P)$ for these valuations in the pointwise order,
$\mathcal V_{\leq1}(P)$ for those of mass at most one, and $\delta_x$ for the Dirac mass at $x$.
For a Scott-continuous $f$, pushforward is given by $(f_*\nu)(U)=\nu(f^{-1}U)$.

\section{Countably many tests for Scott products}
\label{rect:section}

Xu's finite-product theorem uses a countable complete test family on
each factor \cite[Theorem~3.1]{XuFirst}. Its construction produces upper sets generated by countably many points.
Restricting the tests to these upper sets permits factors with no
countable complete test family.

\begin{theorem}\label{rect:product}
Let $P_1,\ldots,P_k$ be nonempty dcpos. For each $i$ suppose there
are a subset $M_i\subseteq P_i$ and a countable family $\mathcal T_i$
of directed subsets of $P_i$ with the following properties.
\begin{enumerate}
\item Each Scott open $O$ of $P_i$ satisfies $O=\uparrow(O\cap M_i)$.
\item For every countable $G\subseteq M_i$, if $U=\uparrow G$
      satisfies
      \[
                 \sup D\in U\ \Longrightarrow\ D\cap U\ne\varnothing
                       \qquad(D\in\mathcal T_i),
      \]
      then $U$ is Scott open in $P_i$.
\end{enumerate}
Then
\[
              \sigma\!\left(\prod_{i=1}^k P_i\right)
                         =\prod_{i=1}^k\sigma(P_i).
\]
There is no cardinality condition on $M_i$. In particular, a factor
with a countable complete test family can take $M_i=P_i$ and use
that family for $\mathcal T_i$.
\end{theorem}

\begin{proof}
Fix $x\in W\in\sigma(\prod_iP_i)$. Successively apply (1) to the open
sections through the current tuple, replacing $x_i$ by $a_i\in M_i$
below it while staying in $W$. Start with $F_i=\{a_i\}$ and visit each
pair $(i,D)$, $D\in\mathcal T_i$, infinitely often as in
\cite[proof of Theorem~3.1, (3.2)--(3.3)]{XuFirst}. Maintain
$\prod_iF_i\subseteq W$ with each $F_i$ finite. If $\sup D\in\uparrow F_i$,
the intersection $O$ of the sections of $W$ at tuples in
$\prod_{j\ne i}F_j$ is a Scott neighbourhood of $\sup D$. Choose
$d\in D\cap O$ and then, by (1), $m\in M_i\cap O$ below $d$. Adding
$m$ to $F_i$ preserves the box and makes $d\in\uparrow F_i$.

Let $G_i$ be the union of the successive $F_i$. If $\sup D\in\uparrow G_i$,
it lies in $\uparrow F_i$ at some stage, and
the next visit to $D$ makes $D\cap\uparrow G_i\ne\varnothing$. Thus each
$\uparrow G_i$ is Scott open by (2). Their product contains $x$ and lies
in $W$ since every finite tuple of selected points occurs together at some
stage. The reverse inclusion follows from continuity of the projections.
\end{proof}

Finite-coordinate truncation gives the arbitrary-product version \cite[Proposition~3.6]{XuFirst}.
\begin{corollary}\label{rect:arbitrary}
Let $(P_i)_{i\in I}$ be a family whose members satisfy the two
hypotheses of Theorem~\ref{rect:product}. If all but finitely many
$P_i$ have least elements, then
$\sigma(\prod_{i\in I}P_i)=\prod_{i\in I}\sigma(P_i)$.
\end{corollary}

A weak basis $M_i$ satisfies (1): each $x$ is a directed supremum of
points of $M_i$, so any Scott neighbourhood of $x$ contains one of those points
\cite[Definition~5]{HBG}. Every algebraic dcpo satisfies the criterion with its compact elements
as the weak basis and no tests. For example, $\mathcal P(\N)\setminus\{\varnothing\}$ satisfies
the criterion although it has no countable complete test family \cite[proof of Lemma~6.7]{XuFirst}.

A countably based continuous dcpo satisfies the same criterion. For each basis element $b$ test the
directed set of basis elements way below $b$. If an upper set generated by basis elements contains
such a $b$ and passes the test, it already contains some $a\ll b$.

Weakly way-below approximation by a countable set alone does not imply the second hypothesis of
Theorem~\ref{rect:product}. See the prefix order in Appendix~\ref{app:prefix}.

\section{Stochastic order and exact approximation}
\label{law:section}

\subsection{Directed suprema of laws}
For a nonempty countable poset $K$, let $\operatorname{Prob}(K)$ be the set of
probability distributions on $K$. Write $p(x)=p(\{x\})$ and order
these laws by stochastic domination, defined by
\[
 p\leq q \quad\Longleftrightarrow\quad
 p(H)\leq q(H)\quad\text{for every upper set }H\subseteq K.
\]
When $K$ has a designated least point $o$, its mass records the
deficit of a subprobability law on $K\setminus\{o\}$.

\begin{lemma}\label{law:tests}
The countable family $B_F=K\setminus\bigcup_{x\in F}\downarrow x$,
for finite $F\subseteq K$, determines stochastic order on $\operatorname{Prob}(K)$.
Each $B_F$ is Scott open.
\end{lemma}
\begin{proof}
An upper set $H$ is the intersection of the $B_F$ with
$F\subseteq K\setminus H$ finite. Enumerating $K\setminus H$ gives a
decreasing sequence with this intersection, allowing repetitions if the
complement is finite. Thus inequalities on the $B_F$ pass to $H$ by
continuity from above. Equality on upper sets determines all atoms,
since $p(x)=p(\uparrow x)-p(\uparrow x\setminus\{x\})$.
Principal ideals are Scott closed, so each $B_F$ is Scott open.
\end{proof}

\begin{theorem}\label{law:limit}
For every nonempty countable dcpo $K$, the stochastic order on
$\operatorname{Prob}(K)$ is a dcpo. Every directed family $\mathcal D$ of laws
contains an increasing sequence $(p_j)$ with the same supremum.
There are random variables $X_j$ with laws $p_j$ such that
$X_j\leq X_{j+1}$ almost surely, and the law of
$X_\infty=\sup_j X_j$ is $\sup\mathcal D$. In particular, for every
Scott open $O$ of $K$,
\[
 (\sup\mathcal D)(O)=\sup_{p\in\mathcal D}p(O).
\]
The terminal-law assertion also holds for any increasing sequence and
any monotone coupling of that sequence.
\end{theorem}
\begin{proof}
For each $B_F$ and rational $t<\sup_{p\in\mathcal D}p(B_F)$ choose $p\in\mathcal D$ with
$p(B_F)>t$. Successive upper bounds for these countably many witnesses give an increasing sequence
$(p_j)$ in $\mathcal D$ with $\sup_j p_j(B_F)=\sup_{p\in\mathcal D}p(B_F)$ for every $F$.

Give $K$ the discrete topology. Its probabilities are Radon. Indicators
of upper sets separate $x$ from every $y\not\geq x$ and generate the
discrete topology since $\{x\}=\uparrow x\setminus(K\setminus\downarrow x)$.
Thus $K$ is completely regularly ordered.
Stochastic domination gives the integral inequalities for bounded increasing
functions by integration over their upper level sets. The countable-chain
form of Strassen's theorem \cite{Strassen} due to Edwards
\cite[Theorem~6.4]{Edwards} now gives a monotone coupling $(X_j)$.
Its supremum $X_\infty$ is
measurable, since $\{X_\infty\leq y\}=\bigcap_j\{X_j\leq y\}$ almost surely and the principal
ideals generate all subsets of $K$. For every Scott open $O$, monotone convergence gives
$\Pr(X_\infty\in O)=\sup_jp_j(O)$. On the tests $B_F$, Lemma~\ref{law:tests} identifies this
terminal law as the supremum of both the sequence and $\mathcal D$. The equality for general $O$
follows by sandwiching $\sup_{p\in\mathcal D}p(O)$ between $\sup_jp_j(O)$ and the terminal value.
The same indicator argument applies to any monotone coupling of an increasing sequence.
\end{proof}

Countability is needed for atomic laws. Consider the uniform laws on successive levels of the
Cantor tree of finite and infinite binary words, as in \cite[Section~3]{Mislove}
and \cite[Example~6.1]{JiaMislove}.
At each level $n$ an upper bound must give mass $2^{-n}$ to every subtree, since these disjoint
subtrees already exhaust mass one. It thus gives zero mass to every finite word and to every
infinite branch. No atomic law can be an upper bound.

\subsection{Exactness and discrete valuations}
The ordinary way-below relation $u\ll x$ tests every directed set with supremum at least $x$ for a
member above $u$. The weak relation $u\ll_w x$ tests only those with supremum equal to $x$. A dcpo
is exact if,
for every $x$, the elements $u\ll_w x$ form a directed set with
supremum $x$. Equivalently, it suffices to have some directed subset
of these elements with supremum $x$
\cite[Proposition~2.2]{HYZ}.

On a countable exact dcpo one can choose, for each $x$, a sequence satisfying
\begin{equation}\label{law:path-condition}
 x[n]\ll_w x,\qquad x[n]\leq x[n+1],\qquad \sup_n x[n]=x
 \qquad (n\geq1).
\end{equation}
This follows by taking a cofinal increasing sequence in the countable directed set of weak approximants.

Assume now that $K$ is countable and pointed, with least point $o$.
Write $M$ for its finite-support laws with rational weights. Call
$b\in M$ a rational sublaw of $p$ if $b(x)\leq p(x)$ for all $x\ne o$.
These sublaws are directed in the coordinatewise order off $o$: take maxima
there and put the remaining mass at $o$. Their stochastic supremum is $p$ by
finite truncation and rational approximation on upper sets. When $K$ is exact, fix choices as in
\eqref{law:path-condition}. Since $o[n]\leq o$, we have $o[n]=o$. With $c_n=1-2^{-n}$ set
\begin{equation}\label{law:discount}
 D_n(b)=(1-c_n)\delta_o+c_n\sum_{x\in K}b(x)\delta_{x[n]} .
\end{equation}
On upper sets omitting $o$, \eqref{law:discount} is increasing in $n$ and in
the masses $b(x)$ off $o$. For fixed $b$ its values on the tests $B_F$ tend
to $b(B_F)$, so $D_n(b)\uparrow b$ by Lemma~\ref{law:tests}.

\begin{lemma}\label{law:paths}
Let $K$ be a countable pointed exact dcpo. For every law $p$, every
rational sublaw $b$ of $p$ and every $n\geq1$, one has
$D_n(b)\ll_w p$ in $\operatorname{Prob}(K)$.
\end{lemma}
\begin{proof}
Given any directed family with supremum $p$, use
Theorem~\ref{law:limit} to take an increasing sequence of its members
with coupled states $X_j\uparrow X_\infty$ and terminal law $p$.
On $\{X_\infty=x\}$ the chain eventually dominates $x[n]$.
For every nonbottom $x$ with $b(x)>0$, the probabilities
$\Pr(X_\infty=x,\,X_j\geq x[n])$ therefore increase to
$p(x)\ge b(x)>c_nb(x)$. Choose one $j$ meeting the bound $c_nb(x)$
for each of the finitely many such $x$. For any upper set omitting
$o$, sum over the $x$ for which $x[n]$ is in that set. Distinct
terminal states give disjoint events. Thus the law of $X_j$ dominates
$D_n(b)$, as required.
\end{proof}

\begin{theorem}\label{law:exact}
If $K$ is a countable dcpo and $\operatorname{Prob}(K)$ is exact, then $K$ is exact.
If $K$ has a least element, the converse holds. In the pointed exact case the
weak way-below relation on laws is given by
\begin{equation}\label{eq:weaklaws}
 q\ll_w p
 \quad\Longleftrightarrow\quad
 q\leq D_n(b)\text{ for some rational sublaw }b\text{ of }p\text{ and some }n\geq1.
\end{equation}
\end{theorem}
\begin{proof}
Suppose $K$ is pointed and exact. For fixed $p$ the laws $D_n(b)$ in
\eqref{eq:weaklaws} form a directed family by the two monotonicity properties
of \eqref{law:discount}. Its supremum is $p$, since $D_n(b)\uparrow b$ and
the rational sublaws have supremum $p$. Each member is weakly way below $p$
by Lemma~\ref{law:paths}. This gives exactness and \eqref{eq:weaklaws} by
testing this family and using downward closure in the first argument.

For reflection, let $\operatorname{Prob}(K)$ be exact and fix $x\in K$. If
$q\ll_w\delta_x$, every atom $z$ with $q(z)>0$ satisfies $z\ll_w x$. Indeed, given
a directed set $D$ with supremum $x$, the point masses $\delta_d$ increase directedly
to $\delta_x$ by the Scott-open tests of Lemma~\ref{law:tests}. Thus $q\leq\delta_d$
for some $d\in D$. Evaluating on $K\setminus\downarrow d$ gives $q(\downarrow d)=1$,
so $z\leq d$.

Apply Theorem~\ref{law:limit} to the weak approximants of $\delta_x$. It gives a
coupled sequence with laws $p_j\ll_w\delta_x$ and with path supremum $x$ almost surely.
Since $K$ is countable, $p_j(X_j)>0$ almost surely for each $j$. Choose a path on which
all these events hold simultaneously. Its states are weakly way below $x$ and increase
to $x$, proving exactness of $K$ without any pointedness assumption.
\end{proof}

Preservation of exactness in Theorem~\ref{law:exact} requires the pointedness hypothesis in general. Let $K$ be a countably
infinite antichain with a new top $v$. Every point is compact. If $q\leq\delta_v$, choose distinct
points of the antichain $a_j$ with $q(a_j)<2^{-j-1}$, $j\geq1$. Starting from $\delta_v$, move mass
$2^{-j-1}$ from $v$ to $a_j$ for every $j\geq n$. The resulting laws increase to $\delta_v$, but
the $n$th law assigns more mass to the lower set $\{a_n\}$ than $q$ does. Thus no $q$ is weakly way
below $\delta_v$.

A simple subprobability valuation is a finite sum of weighted Dirac masses
of total weight at most one. A discrete valuation allows a countable sum.
The minimal subprobability valuations form the smallest sub-dcpo of
$\mathcal V_{\leq1}(P)$ containing the simple ones \cite[preprint, Definition~6]{JLMZ}.

\begin{corollary}\label{law:minimal}
On every nonempty countable dcpo $P$, the minimal subprobability
valuations are exactly the discrete subprobability valuations, equivalently
those that extend to a finite measure on the Scott Borel sets.
Their dcpo is exact if and only if $P$ is exact.
\end{corollary}
\begin{proof}
Adjoin a fresh least point to $P$, obtaining $K$. The standard lifting isomorphism identifies
probability valuations on $K$ with subprobability valuations on $P$ by restriction, putting the
missing mass at the new least point in the inverse direction \cite[Lemma~6.1 in the preprint]{GLLift}.
It preserves discreteness. By Lemma~\ref{law:tests} and Theorem~\ref{law:limit}, the laws on $K$
form a sub-dcpo of the probability valuations. Thus the discrete subprobability valuations on $P$
are closed under directed suprema. Each is the supremum of its finite partial sums, which gives
the asserted equality with the minimal valuations.

A bounded discrete valuation has a unique Borel measure extension \cite[Lemma~3.11]{GLJ}.
Conversely all finite Borel measures here are atomic, since countability makes each singleton
$\{x\}=\downarrow x\setminus\bigcup_{y<x}\downarrow y$ Borel.
Adjoining a least point preserves and reflects exactness: a directed set with supremum in $P$
has a cofinal subset in $P$. The last assertion now follows from Theorem~\ref{law:exact}.
\end{proof}

For Johnstone's dcpo the closure of the bounded discrete valuations was established in
\cite[Proposition~3.12 and Theorem~3.13]{GLJ}. Alvarez-Manilla, Edalat and Saheb-Djahromi
\cite[Corollary~4.2]{AES} proved measure extension for bounded directed suprema of simple
valuations. Corollary~\ref{law:minimal} covers the entire minimal class on countable dcpos, a
subprobability case of the extension question in \cite[slide~56]{JiaTalk}.

\subsection{From rational laws to Scott products}
Finite support gives a uniform margin when the nonbottom atom masses are
reduced. This allows rational sublaws to test Scott openness.

\begin{theorem}\label{law:criterion}
Let $K$ be a countable pointed exact dcpo. For $G\subseteq M$, the
upper set $U=\uparrow G$ in $\operatorname{Prob}(K)$ is Scott open if and only if
for each $a\in M\cap U$ some $D_n(a)$ lies in $U$.
\end{theorem}
\begin{proof}
Necessity follows from $D_n(a)\uparrow a$. Conversely, let $p=\sup\mathcal D\in U$.
Choose $a\in G$ below $p$ and $n$ with $D_n(a)\in U$. Let $m$ be
the smallest positive atom mass of $a$. By finite truncation and rational
approximation choose a rational sublaw $b$ of $p$ with
$\sum_{x\ne o}(p(x)-b(x))<(1-c_n)m$.
For an upper set $H$ omitting $o$ we have $D_n(a)(H)\leq c_na(H)$
since $x[n]\leq x$. If $a(H)>0$, then $a(H)\geq m$, so
\[
 b(H)\geq p(H)-(1-c_n)m\geq a(H)-(1-c_n)m\geq c_na(H).
\]
Thus $b\geq D_n(a)$ on all upper sets and $b\in U$. Choose $k$ with
$D_k(b)\in U$. By Lemma~\ref{law:paths}, $D_k(b)\ll_w p$, so $\mathcal D$
meets $U$.
\end{proof}

Restriction to $M$ identifies the Scott opens with the upper subsets $A$ of
$M$ such that each $a\in A$ has some $D_n(a)\in A$. Indeed every Scott
open $U$ equals $\uparrow(U\cap M)$ by rational approximation, and
Theorem~\ref{law:criterion} gives the converse. This verifies the two
hypotheses of Theorem~\ref{rect:product}.

A Scott space is core-compact when its lattice of open sets is continuous.
This includes the Scott space of every continuous dcpo.

\begin{corollary}\label{end:class}
Let $\mathcal E$ be the full subcategory generated under finite products and Scott-continuous
retracts by $\Rcal$, the dcpos with core-compact Scott space, and the stochastic orders
$\operatorname{Prob}(K)$ for countable pointed exact dcpos $K$. Then $\mathcal E$ properly
contains $\Rcal$, and every finite product of its objects has the product of their Scott topologies.
\end{corollary}
\begin{proof}
First consider a finite list of generators from $\Rcal$ and the law spaces. Replace each
$\Rcal$ factor by a representing product. The combined list has only finitely many nonpointed
coordinates. By Theorem~\ref{law:criterion}, the law spaces satisfy the countable tests, so
Corollary~\ref{rect:arbitrary} applies to the combined list and to each group of coordinates.
This gives the product topology after regrouping.
A dcpo with core-compact Scott space has the product equality with every dcpo
\cite[Theorem~II-4.13]{GHK}, so such factors may be inserted one at a time.
The equality descends to retracts \cite[proof of Proposition~4.4]{XuFirst}. Finite products of
retracts are retracts of finite products, giving the assertion for all of $\mathcal E$.
Finally the algebraic dcpo $\mathcal P(\N)\setminus\{\varnothing\}$ has core-compact Scott
space and lies outside $\Rcal$ by Theorem~\ref{st:open}.
\end{proof}

The topological Fubini--Tonelli theorem \cite[Proposition~4.1 in the preprint]{GLJT} now gives
the integral identity for all continuous valuations on pairs in $\mathcal E$ and all nonnegative
Scott-continuous integrands.

\section{Coproducts, products and subdcpos in the retract class}\label{st:sectionpowers}

\subsection{Countable and uncountable coproducts}\label{st:sectioncoproducts}
For $X\in\Rcal$, denote by $d(X)$ the minimum number of nonpointed
factors in a representing product. This rank is monotone under retracts
and is zero exactly for pointed dcpos \cite[Theorem~4.3]{XuSecond}.
Xu obtains the coproduct whenever the product of the summands belongs to
$\Rcal$ \cite[Proposition~4.6]{XuSecond}. The following criterion uses the
summands individually.

For a chain $L$, let $A(L)$ consist of its singletons and its nonempty initial
segments, ordered by inclusion. Directed suprema are unions: whenever a directed
union contains two points, its nonsingleton members are cofinal and are initial
segments. Singletons are compact. A principal segment $\downarrow u$ with $v<u$
is compact as well, since a member of any directed cover containing both $u$
and $v$ contains $\downarrow u$. Every initial segment is the directed union
of its principal segments and the join of its singletons. Thus $A(L)$ is algebraic.
Its noncompact points are exactly the \emph{ascending cuts} $N(L)$, the nonempty
initial segments with no greatest point, ordered by inclusion
\cite[Definition~1.3]{KM}. For countable scattered $L$ (that is, $L$ contains no
copy of the rationals), $N(L)$ is countable \cite[Proposition~2.4, by reversal]{KM},
so $A(L)$ has a countable complete test family \cite[Proposition~3.5]{XuFirst}.

For $\omega\leq\alpha<\omega_1$, form $L_\alpha$ from copies of $\omega$ by placing
block $\xi$ before block $\eta$ whenever $\eta<\xi<\alpha$. Put $Y_\alpha=A(L_\alpha)$.

\begin{theorem}\label{st:boundedcoproduct}
\textup{(a)} A nonempty family $(X_j)_{j\in J}$ in $\Rcal$ with at most
countably many isomorphism types has a
coproduct in $\Rcal$ if and only if $\sup_j d(X_j)<\infty$.
If $|J|\geq2$ and $m=\sup_j d(X_j)$ is finite, the coproduct has rank
between $\max\{1,m\}$ and $m+1$. For $2\leq |J|\leq\aleph_0$ and finite $m$ one has
\begin{equation}\label{eq:rank}
       d\!\left(\coprod_{j\in J}X_j\right)
            =\max\{1,\sup_{j\in J} d(X_j)\}.
\end{equation}

\textup{(b)} For each $\omega\leq\alpha<\omega_1$ the dcpo $Y_\alpha$ is countable,
algebraic and of rank one, and every point is a join of
minimal elements. In every $Y_\alpha$ the nonempty well-ordered chains
realize exactly the order types $0<\beta<\omega^2$. For every nonempty
family $(\alpha_j)_{j\in J}$ of these ordinals, with repetitions allowed,
\[
  \coprod_{j\in J}Y_{\alpha_j}\ \text{exists in }\Rcal
       \quad\Longleftrightarrow\quad \sup_{j\in J}\alpha_j<\omega_1 .
\]
When it exists, its rank is one for countable $J$ and two for uncountable $J$.

\textup{(c)} For a nonempty family of nonempty countable scattered chains $L_j$,
the coproduct of the $A(L_j)$ exists in $\Rcal$ if and only if all the chains
$N(L_j)$ order-embed in one countable scattered chain. If the coproduct exists and has more
than one point, its rank is two when uncountably many $N(L_j)$ are nonempty,
and one otherwise. The one-point coproduct has rank zero.
\end{theorem}
\begin{proof}[Proof of \textup{(a)}]
Let $Y$ be the disjoint union and suppose $|J|\geq2$. Any coproduct
in $\Rcal$ is order isomorphic to $Y$ \cite[Lemma~6.6]{XuFirst}.
Each $X_j$ is a retract of $Y$ by collapsing the other summands, and $Y$
has no least element. Thus $d(Y)\geq\max\{1,\sup_j d(X_j)\}$ if it exists.

For countable $J$ and finite $m=\max\{1,\sup_j d(X_j)\}$, represent $X_j$
using $B_{j,1}\times\cdots\times B_{j,m}\times D_j$, where $D_j$ collects
the pointed factors and one-point factors fill unused places. Each disjoint
union $H_i=\coprod_j B_{j,i}$ has a countable complete test family
\cite[Proposition~6.1(4)]{XuFirst}. The product
$(\prod_{i=1}^m H_i)\times\prod_jD_j$ thus uses at most $m$ nonpointed
factors. To embed $X_j$, tag its first $m$ section coordinates by $j$,
retain its $D_j$ coordinate and insert bottoms elsewhere. On tuples with
common tag $j$, use the given return map for $X_j$; on all other tuples
return one fixed point of $Y$. Tags are constant on directed sets, so
these maps are Scott continuous and split off $Y$. This proves
\eqref{eq:rank}; a single summand is immediate.

Whenever all $X_j$ are retracts of a common $Z\in\Rcal$, the retractions
in the separate copies of $J\times Z$ split off $Y$
\cite[discussion of Question~8.2]{XuSecond}. For \textup{(a)}, group the
summands by isomorphism type. A group of type $X$ is a copower of rank
at most $1+d(X)$. There are at most countably many groups, so the
countable case gives the required upper bound, including the case of
one group.
\end{proof}
\begin{proof}[Proof of \textup{(b)}]
A nonempty initial segment of $L_\alpha$ is determined by the last block it
meets and its nonempty initial segment in that block. The last block has the
least ordinal index met. Thus $Y_\alpha$ is countable, and the absence of a
least element gives rank one. Along a well-ordered chain of initial segments
the last blocks form a well-ordered subset of $\alpha^*$, hence a finite set.
Each contributes at most $\omega+1$ initial segments, and at most one extra
singleton can precede them. Every such chain therefore has type below
$\omega^2$. The principal segments generated by the points of any $n$ blocks
have type $\omega\cdot n$, realizing all smaller types as $n$ varies.

An ascending cut ends in a whole block, so $N(L_\alpha)\cong\alpha^*$. A
countable bound on the indices supplies a common reverse ordinal. Conversely,
the reverse of any countable scattered chain omits some countable ordinal
\cite[\S5.3.2]{Fraisse}, bounding the indices of all $\alpha^*$ that embed in
the chain. Part~\textup{(c)}, proved in Appendix~\ref{app:rank}, now gives
existence and rank.
\end{proof}

The common chain in \textup{(c)} can equivalently be taken to be
$\mathbb Z^\gamma$ for some $\gamma<\omega_1$, with finitely supported
integer sequences compared at the last differing coordinate. These chains
are countable and scattered, and every countable scattered order embeds in
one of them \cite[Definition~15 and Theorem~16]{Clote}.

The necessity in \textup{(c)} extends to any family of algebraic dcpos whose
points are joins of minimal elements. If the coproduct exists, each summand
admits a monotone map to the same countable scattered chain, strictly separating
$x$ from $y$ whenever $x\ll y$ and $y$ is noncompact (Appendix~\ref{app:rank}).
Two ascending cuts $C\subsetneq D$ satisfy $C\ll D$, since for any
$u\in D\setminus C$ the compact segment $\downarrow u$ lies between them.

There is a sharp threshold for a hypothesis on well-ordered chains in the
family of \textup{(c)}. If their types are all at most some ordinal $\gamma<\omega^2$,
choose a positive integer $n$ with $\gamma<\omega\cdot n$. From $n$ strictly
increasing ascending cuts one could choose a cofinal $\omega$-sequence in
each cut above the preceding cut. Their principal segments would form an
$\omega\cdot n$-chain. Thus every $N(L_j)$ embeds in the same finite chain,
and the coproduct exists. By \textup{(b)}, allowing all types below $\omega^2$
already permits failure. If no summand of an arbitrary family has an infinite
strictly ascending sequence, the disjoint union has the empty complete test
family \cite[Lemma~2.3]{XuFirst}, so every such nonempty family has a coproduct.

Taking $\aleph_1$ copies of $Y_\omega$ gives a coproduct of rank two by \textup{(b)}.
Both outcomes persist when every summand has a different isomorphism type.
Take one summand for each infinite countable limit ordinal
$\alpha$. The family $Y_\alpha$ has no coproduct, and $N(L_\alpha)\cong\alpha^*$
distinguishes all its summands. The family $A(\alpha^*+L_\omega)$ has a coproduct
of rank two by \textup{(c)}. The prefix $\alpha^*$ adds no ascending cut and
contributes only finitely many principal segments to any well-ordered chain.
Thus $N(\alpha^*+L_\omega)\cong\omega^*$, and the chain spectrum is again all
$0<\beta<\omega^2$. These summands too are pairwise nonisomorphic. The intersection
of their ascending cuts in a given summand is the prefix $\alpha^*$, which has
no least point. The nonminimal elements below every noncompact point are exactly
the nonempty initial segments of that prefix and have type $\alpha^*$.

For an arbitrary nonempty family of dcpo chains $C_i$, their disjoint union
is a coproduct in $\Rcal$. Indeed, \cite[proof of Theorem~4.11]{XuSecond}
represents $C_i$ as a retract of $K_i\times L_i$ with $K_i$ a reverse ordinal
and $L_i$ a complete chain. In $K=\coprod_i K_i$ every directed set has a
largest element. Tagging the $K_i$ coordinate gives a retraction from
$K\times\prod_i L_i\in\Rcal$ onto the disjoint union: fill unused coordinates
with bottoms and read the retraction indexed by the tag.

\begin{theorem}\label{st:coproduct}
There is an algebraic dcpo $P$ with a greatest element and a singleton complete test family such that
$d(P^n)=n$ for every $n\geq1$. In particular, $(P^n)_{n\geq1}$
has no coproduct in $\Rcal$, and its order product does not belong to $\Rcal$.
Moreover, two points of $P$ have a countably infinite antichain as their set of
common lower bounds.
\end{theorem}
Appendix~\ref{app:rank} constructs $P$. The obstruction in both cases is the same:
each $P^n$ is a retract of the order product (fix the other coordinates) and of
the disjoint union (collapse the other summands to a point).
Either object in $\Rcal$ would therefore bound all the integers $d(P^n)=n$.
For a nonempty family of positive powers with bounded exponents, let $N$
be the largest exponent. Its coproduct has rank $N+1$ if $P^N$ occurs
uncountably often, and rank $N$ otherwise (Appendix~\ref{app:rank}).
Thus both rank bounds in Theorem~\ref{st:boundedcoproduct}\textup{(a)}
are attained at every positive rank.

The disjoint union $Y=\coprod_{n\geq1}P^n$ also answers Questions~8.3 and~8.4
for algebraic dcpos and Scott-open subsets. Since $P$ is algebraic, its finite powers
and their disjoint union $Y$ are algebraic. The liftings $(P^n)_\bot$
are pointed members of $\Rcal$, so their disjoint union belongs to $\Rcal$
\cite[Theorem~4.4 and Proposition~4.6]{XuSecond}. Removing the new bottoms
leaves $Y$ Scott open, since each directed set stays in one summand.

\subsection{Arbitrary order products}

\begin{lemma}\label{st:coinitial}
For $X\in\Rcal$, each $x\in X$ has a Scott-open neighbourhood contained in
$\uparrow C$ for some countable $C\subseteq X$.
\end{lemma}
\begin{proof}
Fix a representing retraction $X\xrightarrow{e}\prod_i B_i\xrightarrow{r}X$.
In each of the finitely many nonpointed factors, choose one point from each test
in a countable complete family and adjoin $e_i(x)$ to these points, obtaining $C_i$.
The upper set $\uparrow C_i$ meets every test and is Scott open. Intersecting its
inverse images under the corresponding coordinate maps gives a neighbourhood of $x$.
Each point there lies above the return image of a tuple chosen from the $C_i$ with
bottoms elsewhere. These countably many images give $C$.

\end{proof}

\begin{theorem}\label{st:powers}
Let $(P_i)_{i\in I}$ be a family in $\Rcal$. Its order product belongs to $\Rcal$ if and
only if, for all but finitely many $i$, every principal ideal of $P_i$ has a least element.
In particular, $(\omega^*)^I\in\Rcal$ if and only if $I$ is finite, where
$\omega^*=(\N,\geq)$.
\end{theorem}
\begin{proof}
Suppose infinitely many factors have a principal ideal without a least element.
Choose distinct such indices $i_{nk}$, $n,k\in\N$, and a product point $x$ for which
each $\downarrow x_{i_{nk}}$ has this property. If the product were in $\Rcal$,
Lemma~\ref{st:coinitial} would give a neighbourhood $U$ of $x$ contained in
$\bigcup_n\uparrow c_n$, repeating points if necessary. At $i=i_{nk}$ choose
$y_i\leq x_i$ with $(c_n)_i\not\leq y_i$. Otherwise $(c_n)_i$ would be the least
element of $\downarrow x_i$. Set $y_i=x_i$ elsewhere. Restoring finitely many
coordinates of $y$ to their values in $x$ gives a directed family with supremum $x$.
Each member misses every $\uparrow c_n$, since some $i_{nk}$ in each row remains
unrestored. This contradicts Scott openness of $U$.

Conversely, in a factor with the stated property, write $m(p)=\min\downarrow p$.
If $p\leq q$, then $m(q)\leq p$ and minimality in both ideals gives $m(p)=m(q)$.
The factor is therefore a disjoint union of the pointed subdcpos $\uparrow m(p)$,
with no comparisons between distinct summands. Each summand is a retract: fix it
and send the others to its least element. The product of all factors of this kind
is the disjoint union, over the choices of one summand per factor, of the corresponding
products of pointed objects of $\Rcal$. These products are pointed objects of $\Rcal$,
and their disjoint union belongs to $\Rcal$ by \cite[Theorem~4.5 and Proposition~4.6]{XuSecond}.
Taking the product with the finitely many remaining factors completes the proof.
\end{proof}

Each factor of a nonempty product is a retract of it, by fixing all other coordinates.
Thus the factorwise membership hypothesis is also necessary.
For continuous dcpos the same condition characterizes continuity of the product:
all but finitely many factors must be disjoint unions of pointed components
\cite[Exercise~I-2.18(v), p.~90]{GHK}. Thus for continuous factors in $\Rcal$,
membership of the product is equivalent to continuity. More generally a
product of members that falls outside $\Rcal$ cannot itself be continuous,
since its factors are retracts and continuity passes to retracts.

Every nonempty dcpo chain belongs to $\Rcal$ \cite[Theorem~4.11]{XuSecond}.
For chains the criterion is therefore simply that only finitely many factors lack a
least element: a lower bound of a whole principal ideal in a chain is a lower bound
of the chain. This applies to reverse ordinal chains of uncountable coinitiality as well.

For general factors in $\Rcal$, the order product belongs to $\Rcal$ \emph{and} has
the product Scott topology exactly when all but finitely many factors are pointed.
Indeed, equality of the topologies forces all but finitely many factors to be filtered
\cite[Theorem~5.2]{XuFirst}. A filtered disjoint union of pointed components has only
one component. The converse is \cite[Theorem~4.5]{XuSecond}.
For instance, $(\omega^*)^{\N}$ has a compatible Scott square by reindexing and
\cite[Theorem~5.6]{XuFirst}, while Theorem~\ref{st:powers} excludes it from $\Rcal$.
For Xu's function-space question \cite[Question~7.2]{XuFirst}, the product
criterion applies to every nonempty antichain source. For such an $A$ and $Q\in\Rcal$, $[A\to Q]\cong Q^A$.
Hence $[A\to Q]\in\Rcal$ exactly when $A$ is finite or every principal ideal of
$Q$ has a least element. Xu proved failure of Cartesian closedness in
\cite[Theorem~5.11]{XuSecond}.

\subsection{Open and closed subdcpos}\label{st:sectionsubdcpos}
Xu proved that every unattained directed supremum must be the supremum
of a member of any prescribed complete test family \cite[Lemma~2.5]{XuFirst}.
There are only countably many such values in a factor of a representing product.

\begin{lemma}\label{st:countableimage}
Suppose every point of $X$ is the supremum of a directed subset of a
fixed countable $K\subseteq X$. Every Scott-continuous map $f:X\to B$
to a dcpo with a countable complete test family has countable image.
\end{lemma}
\begin{proof}
The image lies in the union of $f(K)$ and the countable set of unattained directed suprema in $B$,
since $f(\sup D)=\sup f(D)$ for each directed $D\subseteq K$.
\end{proof}

\begin{lemma}\label{st:erase}
Suppose each point of $X$ is the supremum of a nonempty set of minimal
elements. For any representing retraction of $X$, its section and
retraction induce a retraction through the product of the nonpointed
factors alone.
\end{lemma}
\begin{proof}
After the section $e$, replace all pointed coordinates by their least
elements, then apply the retraction $r$. The resulting map $g$ lies
below the identity and fixes every minimal element. By monotonicity,
$g(x)$ bounds from above the minimal elements with supremum $x$.
Thus $g(x)=x$, giving the desired retraction.
\end{proof}

For a countably based continuous dcpo in which each point is a join of minimal elements,
membership in $\Rcal$ is equivalent to countability. Indeed, Lemmas~\ref{st:countableimage}
and~\ref{st:erase} embed any such member in a finite product of countable images.
Conversely, a countable continuous dcpo has a countable complete test family
\cite[Proposition~3.5]{XuFirst}.

\begin{theorem}\label{st:open}
For any set $I$ and nonempty Scott-open $U\subseteq\mathcal P(I)$, the following
are equivalent: $U\in\Rcal$, $U$ is compact in its Scott topology, and $U$ is a finite union of principal
filters generated by finite sets. In this case $U\in\Ccal$. In every other case,
$U$ has the countably based algebraic dcpo
$U_*=\mathcal P(\N)\setminus\{\varnothing\}$ as a Scott-continuous retract.
\end{theorem}
\begin{proof}
The nonempty finite sets form a countable compact basis of $U_*$, and every member
is the join of its singletons. The preceding observation gives $U_*\notin\Rcal$,
strengthening \cite[Lemma~6.7]{XuFirst}.

Let $\mathcal F$ be the family of minimal finite members of $U$.
Their principal filters are compact open sets covering $U$, with none redundant.
Thus $U$ is compact exactly when $\mathcal F$ is finite. In that case, with
$H=\bigcup\mathcal F$, the map $x\mapsto(x\cap H,x\setminus H)$ identifies $U$
with $(U\cap\mathcal P(H))\times\mathcal P(I\setminus H)$, which belongs to $\Ccal$.

Otherwise choose distinct $F_n\in\mathcal F$. On the countable set $\bigcup_n F_n$,
pass to a subsequence whose indicators converge pointwise to the indicator of a set $B$.
No finite member of $U$ is contained in $B$, since it would eventually be contained
in every $F_n$ of the subsequence, contradicting minimality and distinctness.
Hence $B\notin U$. Each $F_n\setminus B$ is nonempty and finite, and each of its
points occurs in only finitely many such differences. Pass to a further subsequence
on which the differences are pairwise disjoint, and index it by $\N$.
Choose $h:I\setminus B\to\N$ equal to $n$ on $F_n\setminus B$. Then
\[
  e(T)=\bigcup_{n\in T}F_n\quad(T\in U_*),\qquad
  r(x)=h[x\setminus B]\quad(x\in U)
\]
preserve nonempty unions. Each $r(x)$ is nonempty since $B\notin U$, and
$r(e(T))=T$. This gives the asserted retract and excludes $U$ from $\Rcal$.
\end{proof}

Compactness also suffices for a nonempty open $U$ in any continuous lattice $L$.
Use Xu's retraction $L\xrightarrow{e}\mathcal P(L)\xrightarrow{r}L$
\cite[proof of Proposition~3.2]{XuSecond}. Basic compact opens inside
$r^{-1}(U)$ cover the compact set $e(U)$, so finitely many suffice.
Their union belongs to $\Ccal$ by Theorem~\ref{st:open} and retracts onto $U$.
Necessity fails already for the open subchain $(0,1]$ of $[0,1]$
\cite[Theorem~4.11]{XuSecond}. In any member of $\Rcal$, a Scott-open
counterexample lacks a least element \cite[Proposition~4.9]{XuSecond},
so it cannot be either valuation space of Question~8.5.

\begin{theorem}\label{st:closed}
For a set $I$, all nonempty Scott-closed subsets of $[0,1]^I$ belong to
$\Rcal$ if and only if $|I|\leq2$. Each nonempty Scott-closed subset of the square is a Scott-continuous
retract of the triangle $\{(u,v)\in[0,1]^2:u+v\leq1\}$.
\end{theorem}
The first failure occurs in the unit cube. The set
\[
       D=\{(s,x,y)\in[0,1]^3:s=0\ \text{or}\ x+y\leq1\}
\]
is the union of two Scott-closed members of $\Rcal$: a square at $s=0$ and
the product of the unit interval with the triangle of Proposition~\ref{val:finite}.
Appendix~\ref{app:closed} shows why their union lies outside the class.

Every nonempty finite union $D'=\bigcup_{j=1}^m\downarrow a_j$ in a
continuous lattice $L$ does belong to $\Rcal$. Let $T$ be the proper subsets
of $\{1,\ldots,m\}$ ordered by inclusion. The section sends $x$ to
$(\{j:x\not\leq a_j\},x)$ in $T\times L$, and the return sends $(F,y)$
to $y\wedge\bigwedge_{j\notin F}a_j$. The tests in the section are Scott
open. Directed flags stabilize, and meet with a fixed element preserves
directed suprema in $L$.

The cubic example $D$ is pointed and continuous: the usual way-below
approximants in the cube remain in the lower set $D$. Hence its nonempty-ideal
completion gives a pointed algebraic counterexample by Xu's reduction
\cite[discussion of Question~8.3]{XuSecond}.

\section{Valuation spaces in the retract class}\label{val:section}

For a nonempty antichain $A$, taking atom
masses identifies $\mathcal V(A)$ with $[0,\infty]^A$ and
$\mathcal V_{\leq1}(A)$ with the coordinatewise ordered simplex
\[
 S_A=\{x\in[0,1]^A:\textstyle\sum_{a\in A}x_a\leq1\},
\]
where the sum is the supremum of the finite subsums
\cite[Proposition~7.4 and Remark~7.5]{XuSecond}. Directed suprema in
$S_A$ are coordinatewise, as finite sums preserve directed suprema.

Although a Scott-closed subdcpo of a member of $\Rcal$ can lie outside the class
(Theorem~\ref{st:closed}), nonempty intersections of principal ideals remain in it.
We apply this observation to both valuation spaces and characterize the subprobability
case when the principal ideals of the base are chains.

\begin{lemma}\label{val:lower}
If $Z\in\Rcal$ and $H\subseteq Z$, then every nonempty intersection
$L=\bigcap_{h\in H}\downarrow h$ belongs to $\Rcal$.
\end{lemma}
\begin{proof}
Apply Xu's principal-ideal argument \cite[Proposition~4.8]{XuSecond} simultaneously to the members
of $H$. If $Z\xrightarrow{e}\prod_i B_i\xrightarrow{r}Z$ is a representing retraction, restrict the
$i$th factor to $\bigcap_{h\in H}\downarrow (e(h))_i$. It is nonempty, is Scott closed, inherits a
countable complete test family \cite[Lemma~2.2(2)]{XuSecond}, and retains the least element of
$B_i$ whenever one exists. The maps $e,r$ restrict to a retraction of the resulting product onto
$L$.
\end{proof}

For unrestricted valuations the support map onto the lattice of Scott-closed sets
\cite[Section~5]{FPR} has a Scott-continuous section sending a closed set to the
valuation infinite on opens meeting it and zero elsewhere. Thus if $\mathcal V(P)$
belongs to $\Rcal$, so does that lattice. For a nonempty irreducible Scott-closed set $F$ write
$\eta_F(U)=\mathbf 1_{\{U\cap F\ne\varnothing\}}$. This is a probability
valuation since two opens meeting $F$ have intersection meeting $F$.
In particular $\eta_{\downarrow h}=\delta_h$.

\begin{theorem}\label{val:both}
Let $D$ be the nonempty intersection of a nonempty family $\mathcal F$ of
irreducible Scott-closed subsets of a dcpo $P$, and let $i:D\to P$ be the
inclusion. In either $\mathcal V(P)$ or $\mathcal V_{\leq1}(P)$, pushforward
identifies $\mathcal V_{\leq1}(D)$ with the common lower bounds of the
$\eta_F$, $F\in\mathcal F$. This lower set is principal exactly when $D$ is
irreducible. In particular, for nonempty $H\subseteq P$ with
$D=\bigcap_{h\in H}\downarrow h\ne\varnothing$, we have
\begin{equation}\label{val:diraccone}
 i_*\colon\mathcal V_{\leq1}(D)\ \cong\
 \bigcap_{h\in H}\downarrow\delta_h
\end{equation}
If $D$ has an infinite antichain as a Scott-continuous retract, both
valuation spaces of $P$ lie outside $\Rcal$.
\end{theorem}
\begin{proof}
Any common lower bound $\nu$ has mass at most one and vanishes on each
$P\setminus F$. Modularity and continuity give $\nu(O)=0$ for their union
$O=P\setminus D$. Thus $\nu(W)=\nu(W\cup O)$ depends only on $W\cap D$.
The Scott topology on the closed subdcpo $D$ is the subspace topology:
an open $U$ of $D$ extends to $U\cup O$ in $P$. The support criterion
\cite[Proposition~5.2 in the preprint]{GLSupport} gives the unique
valuation on $D$ with pushforward $\nu$. Its value on $U$ is $\nu(U\cup O)$,
so the inverse preserves order. Conversely, an open meeting $D$ meets
every $F\in\mathcal F$, giving the required domination.

A greatest subprobability valuation on $D$ must dominate all its point
masses and hence give mass one to every nonempty open. Such a valuation
exists exactly when $D$ is irreducible. Finally, an infinite antichain
retract $A$ of $D$ makes $S_A$ a retract of the common lower set.
Proposition~\ref{val:finite} and Lemma~\ref{val:lower} then exclude both
valuation spaces of $P$ from $\Rcal$.
\end{proof}

\subsection{Subprobability valuations and maximal elements}
\begin{proposition}\label{val:finite}
For a nonempty antichain $A$, the simplex $S_A$ belongs to $\Rcal$ if and only if $A$ is finite.
\end{proposition}
\begin{proof}
Appendix~\ref{app:finite} gives the retraction for finite $A$. Every infinite
antichain retracts onto a countably infinite subset, and pushforward preserves
retractions \cite[Proposition~7.2]{XuSecond}. It suffices to exclude $S=S_{\N}$.

Suppose $S\in\Rcal$. Since $S$ is pointed, choose a representing retraction
$S\xrightarrow{e}\prod_{i\in I}B_i\xrightarrow{r}S$ with all factors pointed
\cite[Theorem~4.3]{XuSecond}. Write $u_0$ for the zeroth unit vector and put
$u=u_0/2$. The finite truncations of $e(u)$ increase to $e(u)$. Fix one, $z$,
on a finite coordinate set $F$ with bottoms elsewhere, for which $t=r(z)_0>0$.

Group the tails $b\in S$ with $b_0=0$ and $\sum_{j\geq1}b_j=1/2$ by the
$F$-coordinates of $e(u+b)$. There are only countably many groups: finite
rational vectors approximate each point of $S$ by a directed supremum, so each
coordinate of $e$ has countable image by Lemma~\ref{st:countableimage}.
For a finite nonempty set of tails from one group, let $v$ be their coordinatewise
maximum and put $\lambda=1/\max\{1,\sum_j v_j\}$. Use the group's common
coordinates on $F$ and those of $e(\lambda v)$ elsewhere to form $w$. Then
$w\geq z$. For each selected $b$, it also dominates $e(\lambda b)$, since
$\lambda b\leq u+b$ and $\lambda b\leq\lambda v$. Thus $r(w)$ has at least
$t$ at zero and dominates $\lambda v$ on the tail. Its total mass gives
\[
                    t+\min\{1,\textstyle\sum_j v_j\}\leq 1.
\]
Consequently the coordinatewise supremum of each group has mass at most $1-t$,
by taking the directed supremum over its finite maxima.

List these summable upper bounds as $v^{(n)}$, $n\geq1$, repeating them if
necessary. Choose distinct $j_n\geq1$ with $v^{(n)}_{j_n}<2^{-n-1}$. The tail
assigning $2^{-n-1}$ to $j_n$ and zero elsewhere has mass $1/2$ and is dominated
by none of the listed vectors, a contradiction.
\end{proof}

\begin{theorem}\label{val:classification}
If $\mathcal V_{\leq1}(P)\in\Rcal$, then $\Sigma P$ has finitely many
irreducible components. In particular, if $\Sigma P$ is sober, $P$ has
finitely many maximal elements. When every principal ideal of $P$ is a chain,
$\mathcal V_{\leq1}(P)\in\Rcal$ if and only if $P$ has finitely many maximal
elements.
\end{theorem}
\begin{proof}
A space with infinitely many irreducible components has a countable family
of pairwise disjoint nonempty opens \cite[Lemma~3.3.9 and Remark~3.2.0.2]{Corcos}.
For such opens $U_n$ of $P$, choose $x_n\in U_n$. The Scott-continuous maps
$a\mapsto\sum_n a_n\delta_{x_n}$ and $\nu\mapsto(\nu(U_n))_n$ exhibit
$S_{\N}$ as a retract of $\mathcal V_{\leq1}(P)$. Disjointness bounds the
sum of the evaluations by one and makes their composite the identity on
$S_{\N}$. Proposition~\ref{val:finite} proves the first assertion. In a
sober Scott space, the irreducible components are exactly the principal
ideals of maximal elements.

Suppose every principal ideal is a chain. Then $P$ is continuous
\cite[Lemma~2.1]{ChenRB}, hence Scott sober \cite[Corollary~II-1.12]{GHK}.
It remains to prove sufficiency. Let $M$ be the finite set of maximal elements.
Every point lies below one of them by Zorn's lemma. Write $V_x=\{y:x\ll y\}$,
let $B_x=\{m\in M:x\leq m\}$ and, for
$\varnothing\ne B\subseteq M$, let $U_B=P\setminus\bigcup_{m\notin B}\downarrow m$.
Then $V_x\subseteq U_{B_x}$, and disjoint $B,C$ give disjoint $U_B,U_C$.
For every partition $\pi$ of $M$ the tuple $(\nu(U_B))_{B\in\pi}$ therefore
lies in the finite simplex $S_\pi$. Use these tuples together with
$(\nu(V_x))_{x\in P}$ as a Scott-continuous section into
$[0,1]^P\times\prod_\pi S_\pi\in\Rcal$. For an arbitrary point $(z,(t^\pi)_\pi)$
of this product put
\[
 h(x)=\min\bigl(\{z_x\}\cup\{t^\pi_{B_x}:B_x\in\pi\}\bigr).
\]
For each Scott open $U$, return the supremum of $\sum_{x\in F}h(x)$ over
finite antichains $F\subseteq U$. This is a continuous valuation by
\cite[Lemma~3.8]{ChenRB}. For incomparable $x,y$, the sets $B_x,B_y$ are
disjoint because principal ideals are chains. Thus the blocks $B_x$ for
$x\in F$ extend to a partition of $M$, whose simplex bounds the sum by one.
The return map preserves directed suprema by finite minima, finite sums and
pointwise suprema. On the section, $h(x)=\nu(V_x)$, and
\cite[Lemma~3.9]{ChenRB} recovers $\nu$ from these values.
\end{proof}

If either valuation space of $P$ belongs to $\Rcal$, the same necessity
applies to every nonempty intersection $D$ of a nonempty family of
irreducible Scott-closed sets: Theorem~\ref{val:both} and
Lemma~\ref{val:lower} give $\mathcal V_{\leq1}(D)\in\Rcal$.
Thus $\Sigma D$ has finitely many irreducible components.

For the dcpo $P$ of Theorem~\ref{st:coproduct}, formula~\eqref{val:diraccone}
identifies $S_{\N}$ with the common lower bounds of two Dirac masses in both
valuation spaces. Lemma~\ref{val:lower} and Proposition~\ref{val:finite}
therefore exclude both spaces from $\Rcal$. The simplex itself is a pointed
bounded-complete RB-domain \cite[Theorem~4.3]{ChenRB}. It is Scott closed in the
unrestricted valuation space $[0,\infty]^{\N}$ of the same antichain by the
bounds on its finite coordinate sums. Thus one simplex witnesses failure for
continuous dcpos, Scott-closed subdcpos and subprobability valuations.

\begin{corollary}\label{val:examples}
Neither valuation functor preserves $\Rcal$, even on a countable dcpo
of height two. Both valuation spaces of $J^n$ also lie outside $\Rcal$ for every $n\geq1$,
where $J$ is Johnstone's dcpo.
\end{corollary}
\begin{proof}
Adjoin two incomparable maxima to a countably infinite antichain, both
above every point. The resulting dcpo has an empty complete test family,
and the common predecessors of its maxima form the original antichain.
In the standard presentation of $J$ \cite{Johnstone}, the common
predecessors of $(0,\infty)$ and $(1,\infty)$ are the row
$\{(i,0):i\in\N\}$ together with $(0,1)$. Sending $(0,1)$ to $(0,0)$
and fixing the row gives a Scott-continuous retraction onto this infinite
antichain. In both cases the Dirac lower cone in \eqref{val:diraccone} gives the obstruction. Finally $J$ is a
retract of $J^n$ for $n\geq1$, and both valuation functors preserve
retractions.
\end{proof}

Under the chain-ideal hypothesis the unrestricted valuation space is a
bounded-complete domain \cite[Theorem~5.3]{ChenRB} with a greatest element,
hence a continuous lattice in $\Rcal$ \cite[Proposition~3.2]{XuSecond}.
For subprobabilities, finiteness of maximal elements alone is insufficient:
the dcpo in Theorem~\ref{st:coproduct} has a greatest element, yet both its
valuation spaces lie outside $\Rcal$.

\section{Valuations on finite powers of Johnstone's dcpo}
\label{jm:section}

Johnstone's dcpo $J=\N\times(\N\cup\{\infty\})$ \cite{Johnstone} has order
\[
 (i,h)\leq(j,k)
 \quad\Longleftrightarrow\quad
 (i=j\text{ and }h\leq k)\ \text{or}\ (k=\infty\text{ and }h\leq j).
\]
Write $m_i=(i,\infty)$ and $D_i=\{(i,k):k\in\N\}$. Every directed set without
a greatest element is cofinal in some $D_i$. These sets consist of the finite-height
points of their respective columns and have suprema $m_i$. Hence $(D_i)_{i\in\N}$ is a countable complete test family, and
every positive finite Scott power of $J$ has the product topology
\cite[Theorem~3.1 and Example~6.13]{XuFirst}.
Every nonempty Scott open contains all but finitely many $m_i$.
Consequently $\Sigma J$ is irreducible and
$\mu(U)=\mathbf{1}_{\{U\ne\varnothing\}}$ defines a probability valuation.
For $n\geq1$ put $V_n=\mathcal V_{\leq1}(J^n)$ and write $V=V_1$.

\subsection{The first valuation spaces and their Scott products}
Put $L=J\cup\{g\}$, where $g$ is a new greatest element, and let $K_n$
be $L^n$ with a single new least element $o_n$. For $W\in\sigma(J^n)$ set
\begin{equation}\label{eq:lift}
 W^*=\{z\in L^n:\text{some }x\in W\text{ satisfies }x_i=z_i
                              \text{ for every }i\text{ with }z_i\in J\}.
\end{equation}
In one coordinate a nonempty $U$ lifts to $U\cup\{g\}$. In a tuple $z$,
hold the coordinates in $J$ fixed. Membership in $W^*$ means that the open
section on the remaining coordinates is nonempty. Irreducibility of the
corresponding power of $J$ shows that lifting preserves finite nonempty
intersections; it also preserves unions. Lifted rectangles are Scott open
in $K_n$ by the one-coordinate formula, so every $W^*$ is Scott open.

\begin{theorem}\label{jp:powers}
For each $n\geq1$, the map $p\mapsto\nu_p$ given by
$\nu_p(W)=p(W^*)$ is an order isomorphism
$\operatorname{Prob}(K_n)\cong V_n$. Finite Scott products of factors drawn from
$\Rcal\cup\{V_n:n\geq1\}$ carry the product of the Scott topologies of the factors.
In particular both $J\times V$ and $V\times V$ have this property.
\end{theorem}

\begin{proof}
\emph{Order embedding.} Lifts preserve unions and binary intersections,
so $\nu_p$ is modular. In a directed union of lifts, each finite set of
atoms in the union lies in one member, giving Scott continuity. Lifts are
upper, so the map preserves order. For $z\in L^n$, the cylinders with sides
$J\setminus\downarrow z_i$ at $z_i\in J$ have union lifting to
$K_n\setminus\downarrow z$. For $z=o_n$ use $J^n$. Thus all nonconstant
tests $B_F$ of Lemma~\ref{law:tests} are lifts, which gives order reflection.

\emph{Surjectivity.} For $n=1$ this is the decomposition of Goubault-Larrecq and
Jia \cite[Theorem~3.4]{GLJ}:
\begin{equation}\label{jp:decomposition}
                  \nu=\sum_{x\in J}p(x)\delta_x+p(g)\mu,
                  \qquad p(o_1)=1-\nu(J).
\end{equation}
Order reflection gives uniqueness. By rescaling, the coefficients of
any finite valuation on $J$ are uniquely determined.

For the induction, let $P$ be any dcpo with
$\sigma(J\times P)=\sigma(J)\times\sigma(P)$ and
$\nu\in\mathcal V_{\leq1}(J\times P)$. For $A\in\sigma(P)$ write
$\lambda_z(A)$, $z\in L$, for the coefficients of
$U\mapsto\nu(U\times A)$ in \eqref{jp:decomposition}. For
$A\subseteq B$ the map
$U\mapsto\nu(U\times B)-\nu(U\times A)$ is a continuous valuation.
Monotonicity follows by applying modularity to $U'\times A$ and
$U\times B$ for $U\subseteq U'$; finite values give continuity on
directed unions. Uniqueness of the coefficients gives
\[
 0\leq\lambda_z(B)-\lambda_z(A)
       \leq\nu(J\times B)-\nu(J\times A).
\]
Hence each $\lambda_z$ is monotone and continuous on directed unions.
It is strict and modular by the corresponding identities on
rectangles and uniqueness of the coefficients. For $W\in\sigma(J\times P)$ let $W_x=\{y:(x,y)\in W\}$. Then
\begin{equation}\label{jp:slices}
 \nu(W)=\sum_{x\in J}\lambda_x(W_x)
                 +\lambda_g(\pi_PW).
\end{equation}
Indeed, projection to $P$ preserves finite intersections of opens
because any two nonempty open fibres in $J$ intersect. The
right-hand side is therefore a continuous valuation; on rectangles
its values are exactly the defining decompositions. Finite unions of
rectangles and then directed unions give \eqref{jp:slices} on all
opens. For $P=J^{n-1}$ the induction hypothesis represents the nonbottom
mass of each $\lambda_z$ on $L^{n-1}$. Use it on the row
$\{z\}\times L^{n-1}$ and put the deficit at $o_n$. By \eqref{eq:lift}
the section of $W^*$ in row $x\in J$ is $(W_x)^*$, and in row $g$ it is
$(\pi_P W)^*$. Thus \eqref{jp:slices} gives exactly the mass of $W^*$.

\emph{Product topology.} The weak approximants in $J$ are described in \cite[Example~3.16]{HYZ}. To
approximate $z\in L^n$, replace each coordinate $m_i$ by $(i,k)$ and keep the others fixed. A
directed set with supremum $z$ eventually dominates this tuple in each coordinate, hence in all of
them at once. In particular a coordinate with supremum $g$ must reach $g$. The tuples increase to
$z$, and $o_n$ approximates itself. Thus $K_n$ is countable, pointed and exact, so its law space and every factor in $\Rcal$
belong to the class of Corollary~\ref{end:class}. That corollary gives the product equality.
\end{proof}

Let $r_d(q)$ be the mass of the all-$g$ tuple in the law representing
$q\in V_d$. Its singleton is Scott open in $K_d$, since a directed set
with that supremum attains $g$ in all coordinates simultaneously. Thus
$r_d$ is Scott continuous by Theorem~\ref{law:limit}. Unit mass there
represents $\mu_d$, equal to one on every nonempty open of $J^d$, and
$q\geq r_d(q)\mu_d$. Write $r=r_1$ and $\mu=\mu_1$ in dimension one.

\begin{proposition}\label{jm:pure}
Let $d\geq1$, let $P$ be a dcpo and let $W$ be Scott open in $P\times V_d$.
If $(x,t\mu_d)\in W$ with $0<t\leq1$, there is an $s\in(0,t)$ for which
the following set, written with $\mu=\mu_d$ and $r=r_d$, is a product-open
neighbourhood of $(x,t\mu_d)$ contained in $W$:
\begin{equation}\label{jm:pure-rectangle}
         \{y:(y,s\mu)\in W\}\ \times\ \{q:r(q)>s\}.
\end{equation}
\end{proposition}
\begin{proof}
Choose $s<t$ with $(x,s\mu_d)\in W$ by Scott openness along the ray.
The first factor in \eqref{jm:pure-rectangle} is an open section, and continuity
of $r_d$ gives openness of the second. Each $q$ in that factor dominates
$s\mu_d$, and $r_d(t\mu_d)=t$.
\end{proof}

\begin{corollary}\label{jm:outside}
For every $d\geq1$, $V_d$ lies outside $\Rcal$, is directly indecomposable,
and has a nonsober Scott space. In particular it is not continuous and
has no representation $P\times D$ with $P\in\Rcal$ and $D$ continuous.
With $v_j=(m_j,\ldots,m_j)$, the Dirac image has Scott closure equal to
the minimal valuations, precisely the Scott limits of $\delta_{v_j}$.
\end{corollary}
\begin{proof}
Corollary~\ref{val:examples} gives $V_d\notin\Rcal$. Work in
$\operatorname{Prob}(K_d)$. For a tuple $u$ of points $(i,0)$ the lower
interval of $\delta_u$ is the chain of mixtures with $\delta_{o_d}$,
placing $\delta_u$ on an axis of any binary decomposition. If $u,v$ differ
in coordinate $k$, a join of their point masses must be supported on
$\uparrow u\cap\uparrow v$, whose $k$th coordinates are column tops or $g$.
It must also lie below the two point masses with $m_0,m_1$, respectively,
in coordinate $k$ and $g$ elsewhere, impossible for that support.
All $\delta_u$ lie on one axis, since points on different axes have a join.
Every nonbottom law has a positive atom above some $u$, hence dominates a
nonbottom mixture on that axis. The other axis is trivial.

Laws assigning zero mass to tuples with any $g$ coordinate represent precisely
the discrete valuations, hence the minimal ones by Corollary~\ref{law:minimal}.
This class contains the Dirac image and is Scott closed by
Theorem~\ref{law:limit}, since those tuples form a Scott open of $K_d$.
Conversely $(v_j,\ldots,v_j)$ converges to every tuple in $(J^d)^k$: the
finite powers have the product Scott topology and $m_j$ eventually enters
every nonempty open of $J$. For fixed subprobability weights the map
$(x_i)\mapsto\sum_i c_i\delta_{x_i}$ is Scott continuous and its diagonal
values $(\sum_i c_i)\delta_{v_j}$ lie below $\delta_{v_j}$. Thus $\delta_{v_j}$
converges to every simple valuation. Its Scott limits form a lower set
closed under directed suprema, so all minimal valuations are limits.

The closure of the Dirac image is irreducible since $J^d$ is irreducible
and the Dirac map is Scott continuous. Its only possible generic point is $\mu_d$,
since any upper bound of the Dirac masses gives every nonempty open mass
one. But the law of $\mu_d$ charges the all-$g$ tuple. Nonsobriety excludes
continuity \cite[Corollary~II-1.12(1)]{GHK}.
\end{proof}

For the weak topology generated by $\{q:q(U)>a\}$ on $V_d$, this sequence
converges to every point: $\delta_{v_j}(U)=1$ eventually for each nonempty
Scott open $U$.

\subsection{A rectangle and a barycenter fibre at the second iteration}
Fix $d\geq1$. For the rest of this section put $X=J^d$, $V_d=\mathcal V_{\leq1}(X)$ and
$S=\mathcal V_{\leq1}(V_d)$. Let $I=[0,1]$ with its usual order and Scott topology.
For $b\in I$ set $\kappa_b=(x\mapsto b\delta_x)_*\mu_d$ and $\kappa=\kappa_1$.
In particular $\kappa_0$ is the Dirac mass at the zero valuation.
For $O\in\sigma(V_d)$ the map $b\mapsto\kappa_b(O)$ is increasing, takes only the values zero and
one, and preserves directed suprema: if $b\delta_x\in O$, the same inclusion holds at some earlier
member of any directed family with supremum $b$.

\begin{lemma}\label{second:evaluation}
If $c\delta_x\in O\in\sigma(V_d)$ and $c<a<1$, there is a Scott open $U\subseteq X$ containing $x$ such that
\begin{equation}\label{eq:cone-test}
                 \{q:q(U)>a\}\subseteq O .
\end{equation}
\end{lemma}
\begin{proof}
The column approximants of Theorem~\ref{jp:powers} give each $y\in X$
a sequence $y[k]\ll_w y$ increasing to $y$. Since $X$ is countable,
these sequences form a countable complete test family.

Visit each test $D$ infinitely often, keeping a finite set $F$ such that
every placement of total mass $a$ on $F$ belongs to $O$. This holds for
$F=\{x\}$ since $a\delta_x\geq c\delta_x$. Skip a test $D$ unless
some $z\in F$ lies below $\sup D$. Moving mass from $z$ up to $\sup D$
shows that all placements on $F\cup\{\sup D\}$ belong to $O$.

Vary the weights on $F$ and the extra atom over the compact Euclidean
simplex of total mass $a$. For each vector, placing the extra atom at
$v\in D$ gives valuations increasing to its placement at $\sup D$,
so some $v$ puts it in $O$. For fixed $v$ the accepted vectors form a
relatively open set: if $\nu\in O$, some $\theta\nu\in O$ with
$0<\theta<1$, and nearby vectors dominate the scaled weights. This
directed open cover has one member covering the simplex. Add that $v$ to $F$.

Let $U$ be the upper closure of all the selected points. Every test with supremum in $U$ is met at
some subsequent visit, so $U$ is Scott open. If $q(U)>a$, formula~\eqref{eq:lift} and
Theorem~\ref{jp:powers} give finitely many atoms of the representing law in $U^*$ with total weight
greater than $a$. Each dominates a point of $U$ and hence a selected point. Move the masses to
these points, retaining total mass $a$. The resulting simple valuation lies below $q$ and belongs
to $O$ by the construction.
\end{proof}

The multiplication of Jones's valuation monad gives the barycenter
$\beta:S\to V_d$ by $(\beta\alpha)(U)=\int q(U)\,d\alpha(q)$
\cite[preprint, \S III-B, pp.~5--6]{JLMZ}. In particular
$(\beta\kappa_b)(U)=\int_X b\mathbf1_U\,d\mu_d=b\mu_d(U)$, so
$\beta\kappa_b=b\mu_d$. For $U_j=(J\setminus\bigcup_{i\leq j}\downarrow m_i)^d$ we have
\begin{equation}\label{eq:tail-mass}
       r_d(q)=\inf_{\varnothing\ne U\in\sigma(X)}q(U)
                 =\lim_{j\to\infty}q(U_j).
\end{equation}
Every nonempty lift contains the all-$g$ tuple, and the lifts of the $U_j$ decrease to this
singleton. Equation~\eqref{eq:tail-mass} follows from the countable law representation.

\begin{proposition}\label{second:kappa-rectangle}
For any dcpo $P$ and $(x,\kappa)\in W\in\sigma(P\times S)$, choose $0<s,c<1$ with $(x,s\kappa_c)\in
W$. Such a choice always exists, and
\begin{equation}\label{eq:outer-rectangle}
   \{y:(y,s\kappa_c)\in W\}\ \times\
   \{\alpha:r_d(\beta\alpha)>c+(1-c)s\}
\end{equation}
is an open rectangle about $(x,\kappa)$ contained in $W$. Moreover
$\beta^{-1}(\mu_d)=[\kappa,\delta_{\mu_d}]$.
\end{proposition}
\begin{proof}
The $s\kappa_c$ increase to $\kappa$ as $s,c\uparrow1$, by evaluation on opens. If $\kappa_c(O)=1$,
some $c\delta_z$ lies in $O$. For every $c<a<1$, inclusion~\eqref{eq:cone-test} supplies a nonempty
$U$ with $q(U)\leq a+(1-a)\mathbf{1}_O(q)$. Integrate in $q$ and use \eqref{eq:tail-mass} and
$\alpha(V_d)\leq1$ to obtain
\[
 r_d(\beta\alpha)\leq a+(1-a)\alpha(O).
\]
Letting $a\downarrow c$ shows that each valuation in the second factor of
\eqref{eq:outer-rectangle} dominates $s\kappa_c$. Both factors are Scott open and
$\beta\kappa=\mu_d$, so the rectangle has the stated properties. If $\beta\alpha=\mu_d$, the same
estimate gives $\alpha\geq\kappa$ on taking the supremum over $0<s,c<1$.
Every nonempty Scott open of $V_d$ contains its greatest element $\mu_d$, so
$\delta_{\mu_d}$ is greatest in $S$. Conversely, $\alpha\geq\kappa$ implies
$\beta\alpha\geq\beta\kappa=\mu_d$, hence $\beta\alpha=\mu_d$.
\end{proof}

\subsection{Mixtures over the unit interval}
We use the mass formula \eqref{eq:tail-mass} to study increasing functions of the
evaluations $q\mapsto q(U)$.
For a continuous increasing $f:I\to I$ with $f(0)=0$ define
\begin{equation}\label{eq:tail}
 T_f(\alpha)=\inf_{\varnothing\ne U\in\sigma(X)}
                  \int_{V_d} f(q(U))\,d\alpha(q) ,\qquad \alpha\in S .
\end{equation}
Continuity of $f$ here refers to the usual real topology. The opens in this infimum are filtered by
inclusion since $X$ is irreducible.

\begin{lemma}\label{second:moment}
Each $T_f$ in \eqref{eq:tail} is Scott continuous. For the fixed opens $U_j$ of
\eqref{eq:tail-mass}, $T_f(\alpha)=\lim_j\int f(q(U_j))\,d\alpha(q)$.
\end{lemma}
\begin{proof}
First let $f$ be Lipschitz with constant $L>0$. The function
$g(t)=t-f(t)/L$ is increasing, vanishes at zero and takes values in $I$.
For each $U$, the integrals for $f/L$ and $g$ add to $(\beta\alpha)(U)$.
They decrease together as $U$ runs through the nonempty opens under reverse
inclusion, or through the sequence $U_j$. Thus their infima add, in both
cases to $r_d(\beta\alpha)$ by \eqref{eq:tail-mass}. Restriction to the
sequence can only increase either infimum. Equality of the sums gives equality
of each infimum with its sequential limit.

In particular $T_f/L+T_g=r_d\circ\beta$. Both summands are monotone and
their sum is Scott continuous. At a directed supremum neither summand can
increase beyond the supremum of its earlier values, since their directed limits already add up to the value of the sum there. This gives Scott continuity of $T_f$.
Every continuous increasing $f$ under consideration is a uniform limit of
increasing piecewise linear functions vanishing at zero. Since $\alpha$ has
mass at most one, the same uniform error bound holds for all the integrals
and their infima. Both conclusions pass to the uniform limit.
\end{proof}

For $\alpha\in S$ and a nonempty Scott open $U\subseteq X$, write $\alpha_U$ for the
pushforward of $\alpha$ under $q\mapsto q(U)$. It is a subprobability valuation on $I$.

\begin{theorem}\label{second:retract}
The map $e:\mathcal V_{\leq1}(I)\to S$ defined by
\begin{equation}\label{eq:mixture}
   (e\lambda)(O)=\lambda\bigl(\{b:\kappa_b(O)=1\}\bigr),\qquad O\in\sigma(V_d),
\end{equation}
has an affine Scott-continuous left inverse $\pi$. For each $\alpha\in S$, $\pi\alpha$ is the
greatest lower bound of its evaluation marginals $\alpha_U$ in $\mathcal V_{\leq1}(I)$.
It is also the greatest lower bound of the fixed sequence $(\alpha_{U_j})_j$.
In particular $e\lambda\leq\alpha$ if and only if $\lambda\leq\alpha_{U_j}$ for every $j$,
and $e\pi\alpha$ is the greatest mixture below $\alpha$. For any dcpo $P$, every Scott-open neighbourhood of
$(x,e\lambda)$ in $P\times S$ contains a product-open rectangle about that point.
\end{theorem}
\begin{proof}
Since $b\mapsto\kappa_b$ is Scott continuous and $\kappa_b(O)$ takes values in $\{0,1\}$,
the right side of \eqref{eq:mixture} equals $\int_I\kappa_b(O)\,d\lambda(b)$. The integral
formula for the valuation monad \cite[preprint, \S III-B, pp.~5--6]{JLMZ} gives Scott continuity of $e$.

\emph{Order comparison.} For every nonempty $U$, $(e\lambda)_U=\lambda$: on a ray
$(h,1]$ this follows from $b\delta_x(U)>h$ precisely when $b>h$ and $x\in U$,
and on $I$ it follows from total mass. Hence $e\lambda\leq\alpha$ implies
$\lambda\leq\alpha_U$ for every $U$.

Conversely suppose these marginal inequalities hold and let $O$ be Scott open in $V_d$.
If its parameter set in \eqref{eq:mixture} is $(h,1]$, take $h<c<t<1$. Some
$c\delta_x$ belongs to $O$. Lemma~\ref{second:evaluation} gives a nonempty $U$ with
$\{q:q(U)>t\}\subseteq O$, and hence
\[
          \lambda((t,1])\leq\alpha_U((t,1])\leq\alpha(O).
\]
Let $t\downarrow h$. An empty parameter set contributes zero; the full parameter set
contains zero, which forces $O=V_d$ and gives the inequality by total mass. This proves
that $e\lambda\leq\alpha$ exactly when $\lambda$ is a lower bound of all $\alpha_U$.

\emph{The marginal lower bound.} Put $(\pi\alpha)(\varnothing)=0$ and set
\begin{equation}\label{eq:projection}
 \begin{aligned}
 (\pi\alpha)(I)&=\alpha(V_d),\\
 (\pi\alpha)((h,1])&=\sup_{h<t<1}\ \inf_{\varnothing\ne U\in\sigma(X)}
                      \alpha_U((t,1]),\qquad 0\leq h<1 .
 \end{aligned}
\end{equation}
These tails decrease with $h$, are bounded by the total mass, and each is the supremum
of the tails at thresholds strictly greater than $h$. This gives continuity under directed unions of rays. The opens of $I$ form a chain, and an open cover of $I$ contains
$I$, so the formula defines a continuous valuation. Its tails are bounded by those of every
$\alpha_U$. Any common lower bound has the same continuity under unions of rays and hence
is bounded by \eqref{eq:projection}. Thus $\pi\alpha$ is the greatest lower bound.
In particular $\pi e\lambda=\lambda$, and the order comparison identifies
$e\pi\alpha$ as the greatest mixture below $\alpha$. Formula~\eqref{eq:projection}
also gives affinity of $\pi$. The evaluations for two valuations decrease along
the same filtered family of opens, so their infima commute with a convex
combination. The outer suprema do likewise as $t$ decreases to $h$.

\emph{Continuity and rectangles.} For $h<u<v<1$ let $f$ be zero up to $u$, linear
from zero to one on $[u,v]$, and one from $v$ onwards. It lies between the indicators of
$(v,1]$ and $(u,1]$. Taking the supremum over $h<u<v<1$ gives the tail
in \eqref{eq:projection} as $\sup_f T_f(\alpha)$. This argument also applies
to the sequence $(\alpha_{U_j})_j$ alone: its greatest lower bound has the same tail
formula with the infimum over $j$. Lemma~\ref{second:moment} gives the same
value of $T_f$ for either family. Their greatest lower bounds therefore have
identical tails and total mass. The lemma also gives Scott continuity of every
ramp moment, hence of every tail of $\pi\alpha$ and of $\pi$ itself.

The interval powerdomain is continuous \cite[Theorem~8.2]{JonesPlotkin}, so its Scott product
with $P$ has the product topology \cite[Theorem~II-4.13]{GHK}. Given $W$ about $(x,e\lambda)$,
choose an open rectangle $A\times B$ about $(x,\lambda)$ in $(\mathrm{id}\times e)^{-1}W$.
Then $A\times\pi^{-1}B$ contains $(x,e\lambda)$ and lies in $W$ by $e\pi\leq\mathrm{id}_S$.
\end{proof}

The supremum over $t>h$ in \eqref{eq:projection} matters even for Dirac masses.
For $d=1$ take $q=\sum_{k\geq0}2^{-k-1}\delta_{m_k}$ and $\alpha=\delta_q$.
Then $\alpha_{U_j}=\delta_{2^{-j-1}}$. All these marginals give $(0,1]$ mass one,
while their greatest lower bound $\delta_0$ gives it mass zero.

After each further valuation step the induced retract still satisfies $\pi e=\mathrm{id}$ and
$e\pi\leq\mathrm{id}$ by functoriality and monotonicity of pushforward. Its source is again
continuous \cite[Theorem~8.2]{JonesPlotkin}, so the same rectangle argument applies.

For $0<s,t,c,b\leq1$ the ordinary
way-below relation in $S$ satisfies
\begin{equation}\label{eq:outer-way}
             s\kappa_c\ll t\kappa_b
             \quad\Longleftrightarrow\quad s<t\text{ and }c<b .
\end{equation}
Indeed $\pi e=\mathrm{id}$ and $e\pi\leq\mathrm{id}$ let $e$ preserve and
reflect $\ll$ by applying $\pi$ or $e$ to a directed test. Now
$e(s\delta_c)=s\kappa_c$, and the one-atom splitting lemma on $I$ gives
\eqref{eq:outer-way} \cite[Lemma~2.7]{JungTix}. Reducing the outer mass
alone does not even give a weak approximation to $\kappa$, as witnessed
by $\kappa_c\uparrow\kappa$ for $c\uparrow1$.

\begin{corollary}\label{jp:kappa}
For every $\alpha\in S$ we have $(r_d)_*\alpha\leq\pi\alpha$, with equality
when $\alpha$ is minimal or extends to a finite measure on the Scott Borel
sets of $V_d$. For an interval mixture $e\lambda$, minimality and the existence
of such an extension are both equivalent to $\lambda((0,1])=0$.
\end{corollary}
\begin{proof}
Put $\rho=(r_d)_*\alpha$. Since $r_d(q)\leq q(U)$ for every nonempty open $U$,
we have $\rho\leq\alpha_U$, hence $\rho\leq\pi\alpha$. They have the same
total mass. Suppose $\alpha$ extends to a finite measure $m$. For $0\leq h<t<1$,
continuity from above and $q(U_j)\downarrow r_d(q)$ give
\[
 (\pi\alpha)((t,1])\leq\inf_j\alpha_{U_j}((t,1])
 \leq m\{q:r_d(q)\geq t\}\leq\rho((h,1]).
\]
Let $t\downarrow h$ to obtain equality of the tails at $h$. This gives equality
on all finite simple valuations. Since both $\pi$ and $(r_d)_*$ are Scott
continuous, equality passes to all minimal valuations.

For a mixture, $\pi e\lambda=\lambda$, whereas $(r_d)_*(e\lambda)=\lambda(I)\delta_0$
by \eqref{eq:mixture}, since $r_d(b\delta_x)=0$ for every $x$ and $b$.
Equality forces $\lambda((0,1])=0$. In that case $e\lambda$ is a multiple of
the Dirac mass at the zero valuation, so is simple and has a measure extension.
\end{proof}

For $\lambda\in\mathcal V_{\leq1}(I)$ put $M(\lambda)=\int_I b\,d\lambda(b)$
and $u\lambda=(b\mapsto b\mu_d)_*\lambda$. Then $u\alpha_X$ is the
least member of this family above $\alpha$: the inequality
$q\leq q(X)\mu_d$ gives $\alpha\leq u\alpha_X$, and evaluation on
$X$ sends $u\lambda$ to $\lambda$.

\begin{corollary}\label{second:pure-fibres}
For $0\leq t\leq1$, the fibre over $t\mu_d$ is the disjoint union
\[
       \beta^{-1}(t\mu_d)
          =\bigsqcup_{M(\lambda)=t}[e\lambda,u\lambda].
\]
The interval indexed by $\lambda$ consists of the $\alpha$ for which
$\pi\alpha=\alpha_X=\lambda$, equivalently $\alpha_U=\lambda$ on every
nonempty Scott open $U\subseteq X$. Its upper endpoint is its only
member admitting a finite Scott--Borel measure extension and its only
member of the class of minimal valuations. For any dcpo $P$ and $x\in P$,
each Scott-open neighbourhood of $(x,e\lambda)$ or $(x,u\lambda)$ in
$P\times S$ contains a product-open rectangle about that point.
\end{corollary}
\begin{proof}
For nonempty $U$ the marginals $\alpha_U\leq\alpha_X$ have equal total
mass and $M(\alpha_U)=(\beta\alpha)(U)$. Comparable interval valuations
of equal mass and mean coincide: a strict gap between their right-continuous
tails persists on an interval of positive length, and the mean is the
integral of the tail. Thus $\beta\alpha=t\mu_d$ exactly when all the
marginals equal $\lambda=\alpha_X$ with $M(\lambda)=t$.
This common marginal condition is equivalent to $\pi\alpha=\alpha_X=\lambda$
by Theorem~\ref{second:retract}. It gives $e\lambda\leq\alpha\leq u\lambda$;
conversely every nonempty evaluation sends both endpoints to $\lambda$.
The index $\alpha_X$ is unique.

Let $h(b)=b\mu_d$. Since $hr_d\leq\mathrm{id}_{V_d}$,
$u((r_d)_*\alpha)\leq\alpha$. Inside the interval, either minimality or a
finite measure extension gives $(r_d)_*\alpha=\pi\alpha=\lambda$ by
Corollary~\ref{jp:kappa}, hence $\alpha=u\lambda$.
Conversely $\lambda$ is a directed supremum of simple valuations
\cite[Theorem~8.2]{JonesPlotkin}, as is its pushforward $u\lambda$.
It is therefore minimal and admits a measure extension
\cite[Corollary~4.2]{AES}. Finally $r_dh=\mathrm{id}_I$ and
$hr_d\leq\mathrm{id}_{V_d}$. After pushforward the rectangle argument of
Theorem~\ref{second:retract} applies also at $u\lambda$.
\end{proof}

For $0<t\leq1$, the endpoints $\kappa_t$ and $\delta_{t\mu_d}$ thus have
identical evaluation marginals on every nonempty open, and only the
second extends to a finite measure.

\section{Squares and valuation closure}\label{end:section}
Xu's Question~7.3 asks whether a class containing $\Ccal$ can have
compatible finite Scott products and be closed under finite products and
$\mathcal V_{\leq1}$ \cite{XuFirst}. For pointed countably based FS-domains
see \cite[Theorem~5.22]{CKL}. Define the valuation depth of an expression
as the largest number of nested applications of $\mathcal V_{\leq1}$.

\begin{proposition}\label{end:reduction}
Fix $n\geq0$. Consider all objects generated from $\Ccal$ by finite
products and at most $n$ nested applications of $\mathcal V_{\leq1}$.
Their binary Scott products have the product topology if and only if
$\sigma(Z^2)=\sigma(Z)\times\sigma(Z)$ for every $Z$ generated at the
same depth bound from a single dcpo with a countable complete test family.
\end{proposition}
\begin{proof}
The forward implication follows by taking both factors equal. For the
converse, first suppose the two expressions start from finitely many
countably tested bases $B_i$. Each is a retract of their finite disjoint
union $T$, itself countably tested \cite[Proposition~6.1(4)]{XuFirst}.
Use a one-point base for the empty product. Replace the leaves in both
expressions by $T$ and take the product $Z$ of the results. Its depth is
at most $n$. Both original objects are retracts of $Z$, so compatibility
descends from $Z^2$ \cite[proof of Proposition~4.4]{XuFirst}.

For a base product in $\Ccal$, finite-coordinate truncations retaining all
nonpointed factors increase to the identity \cite[proof of Proposition~3.6]{XuFirst}.
Products preserve these approximations, as do pushforwards since the inverse
images of each Scott open increase to that open. Every generated object
thus has finite-stage retractions with section--retraction composites
increasing to the identity. A Scott open in the product of two generated
objects is the union of its inverse images under the paired composites.
Each inverse image is product open by compatibility of the finite stages.
\end{proof}

At depth zero the two topologies coincide by Xu's product theorem \cite{XuFirst}.
For Johnstone's dcpo, Theorem~\ref{jp:powers} gives compatibility for the
entire first valuation spaces. At the next step Corollary~\ref{second:pure-fibres}
gives rectangles at both endpoints of every displayed fibre interval.
Whether $J\times\mathcal V_{\leq1}(V_1)$ has the product Scott topology
remains open.

\appendix
\section{Constructions for the structural results}
\subsection{Ascending cuts and the rank of finite powers}\label{app:rank}
For a chain $H$ write $\mathop{\rm Init}(H)$ for its initial segments,
including the empty one. If $H$ is countable and scattered, so is
$\mathop{\rm Init}(H)$. We also use closure under lexicographic sums over
a scattered order \cite[\S\S6.1.1(1) and 6.1.4(1)--(2)]{Fraisse}.

\begin{proof}[Proof of Theorem~\ref{st:boundedcoproduct}\textup{(c)}]
\emph{Necessity.} Suppose that algebraic dcpos whose points are joins of minimal
elements have a coproduct in $\Rcal$. Their disjoint union has a Scott-continuous
section $e$ into one finite product $\prod_i B_i$ of countably tested factors,
by \cite[Lemma~6.6]{XuFirst} and Lemma~\ref{st:erase}. In each $B_i$ the set
$T_i$ of unattained directed suprema is countable \cite[Lemma~2.5]{XuFirst}.
It is scattered, since a rational chain would yield distinct unattained suprema
at its distinct real cuts. Fix a scattered linear extension $E_i$ of $T_i$
\cite[\S6.5.3]{Fraisse}. Map $b\in B_i$ to the lower closure $p_i(b)$ in $E_i$
of $T_i\cap\downarrow_{B_i}b$. This map is monotone and satisfies
\[
 b<c,\quad c\in T_i\qquad\Longrightarrow\qquad p_i(b)\subsetneq p_i(c),
\]
since $c$ belongs only to the latter segment. The tuple $p=(p_i)_i$ defines a
monotone map from the product to the finite lexicographic product of the chains
$\mathop{\rm Init}(E_i)$, a countable scattered order.

For a noncompact $y$ the compact predecessors of $y$ are directed with supremum
$y$. In at least one coordinate $i$ their images omit $e_i(y)$, since attainment
in every coordinate would give a single compact predecessor with section image
$e(y)$. In that coordinate $e_i(y)\in T_i$. If $x\ll y$, some compact
predecessor $k$ of $y$ dominates $x$, so $e_i(x)\le e_i(k)<e_i(y)$. Hence $pe$
strictly separates $x$ and $y$. In $A(L)$ this applies to every pair of distinct
comparable ascending cuts, giving the required order-embedding of $N(L)$.

\emph{A common representing chain.} Suppose $f:N(L)\to H$ is an embedding,
where $H$ is countable and scattered. Map each $x\in L$ to the lower closure
of $\{f(C):x\notin C\}$ in $H$. This gives an increasing map to
$K=\mathop{\rm Init}(H)$. If an ascending cut $C$ contains $x$ and omits $y>x$,
then $f(C)$ belongs to the value at $y$ alone. Within a fibre no increasing
$\omega$-sequence can have an upper bound in the fibre, since its lower closure
in $L$ would be such a separating cut. Every subset of a fibre bounded above
there is therefore reverse well-ordered. Splitting a countable fibre at an
increasing cofinal sequence (or taking the whole fibre if it has a greatest
point) embeds it into $\sum_{n<\omega}\omega_1^*$. Hence all the $L_j$ embed in
$V=\sum_{k\in K}\sum_{n<\omega}\omega_1^*$.

Put $U=\sum_{\omega^*}V$. Embed each $L=L_j$ in $U$ and choose $h:U\to L$
fixing $L$ so that $u\le x\in L$ implies $h(u)\le x$. If $L$ has a least point,
use one copy of $V$ and send all points outside $L$ to that least point. Otherwise
split $L$ along a decreasing coinitial sequence and embed the successive intervals
in the corresponding copies of $V$. The image is coinitial, so for $u\notin L$
choose $h(u)\in L$ below $u$. The reverse well-ordered blocks of $U$ have a
countable scattered index chain. An ascending cut of $U$ fills all the blocks it
meets, with no last occupied block, and is determined by a cut of this index chain.
Thus $A(U)$ has countably many noncompact points and a countable complete test
family \cite[Proposition~3.5]{XuFirst}.

To retract $A(U)$ onto $A(L)$, use the inclusion and $h$ on singletons. On
nonsingleton initial segments use $I\mapsto\downarrow_U I$ for the section and
$S\mapsto\downarrow_L h[S]$ for the return. The condition on $h$ ensures
$\downarrow_L h[\downarrow_U I]=I$. Both maps are monotone under inclusion
and preserve directed unions, since the nonsingletons are cofinal whenever the
union contains two points. The copower argument in \textup{(a)} now gives the
coproduct as a retract of $J\times A(U)$ for the index antichain $J$, so its
rank is at most two.

Its noncompact points are precisely the tagged ascending cuts. When countably
many or fewer summands have cuts, the algebraic disjoint union itself has a
countable complete test family \cite[Proposition~3.5]{XuFirst}. With uncountably
many such summands, rank at most one would imply a countable complete test
family by Lemma~\ref{st:erase} and \cite[Lemma~2.6]{XuFirst}, contradicting
the same proposition. A union with more than one point has incomparable
minimal elements and hence no least point.
\end{proof}

The map $p$ also bounds the possible index orders of $\omega$-blocks embedded
in a fixed finite product of countably tested factors. Send each block to $p$
of its supremum. Some coordinate of a later block has infinite image, so its
first value is strictly below its supremum in $T_i$. The earlier block's
supremum is at most the first point of the later one. The displayed property
of $p_i$ therefore strictly separates the two block suprema. The index order
embeds in one countable scattered chain, which omits a countable ordinal and a
reverse countable ordinal \cite[\S5.3.2]{Fraisse}.

For $L=\alpha$ an infinite countable ordinal, $A(\alpha)$ has the same existence
and rank criteria as $Y_\alpha$: its principal segments contain $\theta$ forward
$\omega$-blocks whenever $\alpha\geq\omega\cdot\theta$, and $[0,\omega)$ is an
ascending cut. For $L=\alpha^*$ all nonempty initial segments are principal,
so every nonempty family of these examples has a coproduct.

\begin{proof}[Proof of Theorem~\ref{st:coproduct}]
Take pairwise disjoint sets $H_0,H_1,\ldots$, with $H_0$ countably
infinite and $H_k$ uncountable for $k\geq1$. Put $E_{-1}=\varnothing$,
$E_k=\bigcup_{j=0}^k H_j$ and $t=\bigcup_{j\geq0}H_j$. In the powerset of $t$ take
\[
 \begin{aligned}
 P={}&\{\{a\}:a\in t\}\cup\{E_k:k\geq1\}\cup\{t\}\\
    &{}\cup\{E_{k-1}\cup\{a\}:a\in H_k,\ k\geq0\}.
 \end{aligned}
\]
For distinct $a,b\in H_1$ the common lower bounds of $E_0\cup\{a\}$ and
$E_0\cup\{b\}$ are precisely the singletons in $H_0$: their intersection
as sets is $E_0$, and its only subsets in $P$ are those singletons.

A directed subset without a greatest element must contain
nonsingleton proper elements at unbounded levels $k$, since the
subposet of all singletons and any fixed finite range of levels has finite
height. Such a set contains an upper bound of $E_k$ for each $k\geq1$
and has supremum $t$. Thus $P$ is a dcpo, and the chain $(E_k)_{k\geq1}$
is a complete test. Every proper point is compact by the same description of directed sets,
and $t$ is the supremum of the compact points $E_k$. Thus $P$ is algebraic. In particular $d(P^n)\leq n$. Also, $[E_k,t]$
is uncountable for each $k\geq1$, since it contains $E_k\cup\{a\}$ for
every $a\in H_{k+1}$.

Let $S$ be an uncountable set and $r\geq0$. We claim that an injection
from $S\times [E_k,t]^r$ into a product of $m$ countably tested factors,
Scott continuous on each slice $\{s\}\times[E_k,t]^r$, requires $m\geq r+1$.
For $r=0$ an uncountable set cannot inject into the one-point empty product.
Suppose $r>0$ and write $f=(f_i)_{i=1}^m$ for the injection. In each factor
the set $T_i$ of unattained directed suprema is countable
\cite[Lemma~2.5]{XuFirst}. The distinct tuples $f(s,t,\ldots,t)$ cannot all
lie in $\prod_i T_i$. Choose $s,i$ for which $f_i(s,t,\ldots,t)\notin T_i$.
On that slice the diagonal chain $(E_\ell,\ldots,E_\ell)$, $\ell\geq k$,
attains the limiting value in coordinate $i$ at some $\ell$. Monotonicity
then makes this coordinate constant on $\{s\}\times [E_\ell,t]^r$.
Delete coordinate $i$ and use the first free variable in $[E_\ell,t]$
as the new uncountable set of indices. Each remaining slice is Scott
continuous. Applying the claim for $r-1$ gives $m-1\geq r$.

Each point of $P^n$ is a join of tuples of singletons. Lemma~\ref{st:erase}
therefore gives an injection into the $d(P^n)$ nonpointed factors of a
minimal representation. Apply the claim to $[E_1,t]^n$ with $S=[E_1,t]$
and $r=n-1$ to obtain $d(P^n)\geq n$. The coproduct assertion follows
from Theorem~\ref{st:boundedcoproduct}.
\end{proof}

For any nonempty antichain $A$ the copower $A\times P^n$ has rank at
most $n+1$. Its points are joins of tagged tuples of singletons, so
Lemma~\ref{st:erase} again gives an injection into the nonpointed factors.
For uncountable $A$, take $S=A$ and $r=n$ in the claim to get equality.
For countable $A$ its rank is $n$, by the singleton case or \eqref{eq:rank}.
For a bounded family of positive powers, group the summands by exponent.
There are finitely many nonempty groups, and their maximum rank gives the
assertion following Theorem~\ref{st:coproduct} by \eqref{eq:rank}, or
directly if there is just one group.

\subsection{Closed subsets of the square and the cube}\label{app:closed}
\begin{proof}[Proof of Theorem~\ref{st:closed}]
Let $C$ be a nonempty Scott-closed lower set in the square. Its projections
are closed intervals starting at zero, since $C$ contains their coordinate axes
up to directed suprema. A zero-length projection gives a closed interval, which
is a retract of the triangle by projection and an axis section (with rescaling
if needed). Otherwise rescale the two intervals to $[0,1]$. Write
\[
 f(x)=\max\{y:(x,y)\in C\},\qquad g(y)=\max\{x:(x,y)\in C\}.
\]
Both maxima exist by Scott closure. If $x_i\uparrow x$, then $f(x)=\inf_i f(x_i)$:
each $(x_i,\inf_j f(x_j))$ lies in $C$. The same holds for $g$. Thus
\[
 p(x)=(1+x-f(x))/2,\qquad q(y)=(1+y-g(y))/2
\]
are strictly increasing Scott-continuous maps into $[0,1]$ with $p(0)=q(0)=0$.
In $C$ both $x-g(y)$ and $y-f(x)$ are nonpositive. Outside $C$ both are positive.
Hence $(x,y)\in C$ exactly when $p(x)+q(y)\leq1$.
Let $p^*(u)=\max\{x:p(x)\leq u\}$ and define $q^*$ likewise.
Scott continuity of $p$ gives the maximum. Strict increase gives
$p^*p=\mathrm{id}$ and makes $p^*$ Scott continuous: if $u_i\uparrow u$
and $x<p^*(u)$, then $p(x)<u$, so some $p^*(u_i)\geq x$.
The same holds for $q^*$. Consequently $(p,q)$ maps $C$ into the triangle
and $(p^*,q^*)$ maps it back, since $p(p^*(u))+q(q^*(v))\leq u+v$.
This proves the positive direction by Proposition~\ref{val:finite}, including
the one- and zero-coordinate cases.

In three coordinates use $D=\{(s,x,y):s=0\text{ or }x+y\leq1\}$ in the
unit cube. It is Scott closed as a finite union of Scott-closed sets.
If $D\in\Rcal$, take a representing section $e$ and return map $r$ with all
factors pointed \cite[Theorem~4.3]{XuSecond}. Write $u=(1,0,0)$ and
truncate $e(u)$ to a finite coordinate set $F$ with bottoms elsewhere, obtaining
$v_F$. Since $r(v_F)\uparrow u$, choose $F$ so that $r(v_F)$ has positive
first coordinate. The tuple $t\mapsto (e_i(0,t,0))_{i\in F}$ has countable image by
Lemma~\ref{st:countableimage} and finiteness of $F$. Thus some
$0<b<b+\varepsilon<1$ give the same tuple. Put $c=1-b$.
Let $w$ agree with $e(1,b,c)$ on $F$ and $e(0,b+\varepsilon,c)$ elsewhere.
Then $w$ dominates $v_F$, $e(0,b+\varepsilon,0)$ and $e(0,0,c)$. Thus $r(w)$
has positive first coordinate and its other two sum to at least $1+\varepsilon$,
contrary to $r(w)\in D$. For $|I|>3$ fix the other coordinates at zero.
\end{proof}

\subsection{The finite simplex}\label{app:finite}
\begin{proof}[Finite case of Proposition~\ref{val:finite}]
Finite grids also appear in Jung and Tix's construction of deflations for valuations on
finite trees \cite[Section~3]{JungTix}. Here the return map must accept arbitrary, possibly
inconsistent choices across the grid levels. Let $k=|A|$, let $h_n=2^{-n}$ for $n\geq1$, and let $G_n$ be the points of $S_A$ with all
coordinates in $h_n\mathbb Z$. The $G_n$ are finite and pointed, so their product belongs to
$\Ccal$. For $x\in S_A$, let $e_n(x)_i$ be the largest nonnegative grid point strictly below $x_i$,
with value zero at $x_i=0$. Then $x_i-h_n\leq e_n(x)_i\leq x_i$. The map $e=(e_n)_n$ preserves
directed suprema: for positive grid points $a$ the test $e_n(x)_i\geq a$ is equivalent to $x_i>a$.

To define the return map, each grid level reserves enough mass for the other coordinates. For $y\in\prod_n G_n$ put
\begin{equation}\label{eq:grid}
 a_{n,i}=\min_{1\leq m\leq n}(y_{m,i}+h_m)-kh_n,
 \qquad r_i(y)=\sup_{n\geq1}\max\{0,a_{n,i}\}.
\end{equation}
Each term depends monotonically on finitely many finite-grid coordinates and is Scott
continuous. Their pointwise supremum $r_i$ is Scott continuous since the two suprema commute.
Choose a positive candidate $a_{n_i,i}$ for each $i$ in a nonempty set $H$ and put
$n=\min_{i\in H}n_i$. Every candidate is at most $y_{n,i}+h_n$ and one is smaller than
or equal to this bound minus $kh_n$. Thus
\[
              \sum_{i\in H}a_{n_i,i}
              \leq \sum_{i\in H}y_{n,i}+(|H|-k)h_n\leq1.
\]
Taking suprema separately in the finitely many coordinates gives $r(y)\in S_A$. For $y=e(x)$, the minimum in \eqref{eq:grid} lies between $x_i$ and
$x_i+h_n$. Hence $x_i-kh_n\leq a_{n,i}\leq x_i$ and $r(e(x))=x$.
\end{proof}

\section{The role of the open-set tests}\label{app:prefix}
\begin{proposition}\label{rect:weakcounter}
There exists a dcpo $P$ with a countable subset $B$ such that every
$x\in P$ is the directed supremum of points $b\in B$ satisfying
$b\ll_w x$, yet no choice of $M$ and countable $\mathcal T$ satisfies
the two hypotheses of Theorem~\ref{rect:product}.
\end{proposition}
\begin{proof}
Order the finite and infinite binary words by prefix and adjoin $c$ below
every infinite word and incomparable with the finite words. A directed set
containing $c$ and another point has an infinite word as its greatest
member. Every directed set without a greatest member therefore consists
of unboundedly long prefixes of a single infinite word, its supremum.
Thus $P$ is a dcpo. The finite words and $c$ weakly approximate themselves,
and each infinite word is the supremum of its weakly approximating
finite prefixes. Take $B$ to consist of the finite words and $c$.

Condition~(1) forces $c\in M$ by minimality and $s\in M$ for each finite
word $s$ since $\uparrow s$ is Scott open. For each infinite word $\xi$,
the complement of its finite prefixes is the upper set generated by $c$
and the finite words that are not its prefixes. This set is countably
generated in $M$ and fails Scott openness at $\xi$. Any test witnessing
failure consists of unboundedly long prefixes of $\xi$ and has supremum
$\xi$. The uncountably many distinct words require distinct tests.
\end{proof}

\end{document}